\documentclass{article}
\usepackage{Preamble}
\usepackage[textsize=scriptsize]{todonotes}

\DeclareMathOperator{\Aut}{Aut}
\DeclareMathOperator{\fix}{fix}

\title{Counting Invariant Spanning Trees of Symmetric Graphs}
\author{Adriana Ortiz-Aquino and Malcolm Gabbard \\ Department of Mathematics \& Statistics, Whitman College}
\begin{document}
\maketitle
\begin{abstract}
    
   A $\Gamma$-invariant spanning tree of $G$ is a spanning tree of $G$ which is set-wise fixed by $\Gamma$, a subgroup of $Aut(G)$. In 1990 Kano and Sakamoto proved necessary and sufficient conditions for a graph to admit such spanning trees. In this paper, we provide an explicit algorithm to count the total number of $\Gamma$-invariant spanning trees by using Tutte's Matrix-Tree Theorem on a variation of the quotient graph. Using this algorithm we compute the number of invariant spanning trees for a variety of families of graphs, as well as all graphs up to 10 nodes.
\end{abstract}


\section{Introduction}

A \textit{spanning tree} of a graph $G$ is a subgraph of $G$ which is a tree (i.e. a graph with no cycles) containing all of the vertices of $G$. Spanning trees and their properties appear throughout graph theory with research being done into their construction, enumeration, and applications. Applications of spanning trees range many different topics including, but not limited to, reconstruction of evolutionary pathways~\cite{bandelt1999median}, approximating the metric Traveling Salesman Problem~\cite{christofides2022worst}, image segmentation and point clustering~\cite{zahn1971graph}. In particular, the number of spanning trees of a given graph, denoted $\tau(G)$, is an important graph invariant with applications to combinatorics, informatics, electrical network theory, and statistical mechanics, among many other fields. While there are many ways to calculate $\tau(G)$, the most direct way is Kirchhoff's matrix tree theorem which states that $\tau(G)$ is equal to the determinant of any cofactor of the Laplacian of $G$~\cite{kirchhoff1847ueber}. One generalization of this, which we will also make use of, is for directed multigraphs. For a directed multigraph $G$ one can count the number of directed spanning trees of $G$ rooted at a particular vertex $v$, denoted $\tau(G,v)$, in a similar fashion to the non-directed case, taking care which cofactor of the Laplacian we choose.

We explore in this paper a new variant of $\tau(G)$ which counts \textit{invariant} spanning trees of graphs. Specifically, given a graph $G$ and a subgroup $\Gamma$ of $\Aut(G)$, we define $\widetilde{\tau}(G,\Gamma)$ to be the number of spanning trees of $G$ which are, setwise, invariant under $\Gamma$. If $\Gamma=\Aut(G)$ we simply write $\widetilde{\tau}(G)$. To calculate $\ttau(G,\Gamma)$, in Section~\ref{sec:construction-G-gamma} we construct a directed graph $G_\Gamma$ whose nodes are orbits of nodes in $G$ under the action $\Gamma$, denoted $[v]$, and show that trees of $G_\Gamma$ rooted at $[v]$ correspond to invariant spanning trees of $(G,\Gamma)$ via the following theorems. In the following results, an \textit{invertible edge} refers to an edge of $G$ which is fixed by $\Gamma$, but has its end-nodes swapped by some element of $\Gamma$.

\begin{restatable}{theorem}{firstthm}\label{thm: fixed}
Given a graph $G$ and a subgroup $\Gamma$ of $\Aut(G)$ which fixes at least one vertex $v$ in $G$,
$$\widetilde{\tau}(G,\Gamma)=\tau(G_\Gamma,[v]).$$
\end{restatable}

\noindent When there is no fixed vertex, but an invertible edge, we get the following instead:

\begin{restatable}{theorem}{secondthm}\label{thm: inverted edge}
    Given a graph $G$ and a subgroup $\Gamma$  of $\Aut(G)$ which fixes no vertices and has $k\geq 1$ invertible edges, for any invertible edge $\{v,w\} \in E(G)$:
    $$\widetilde{\tau}(G,\Gamma)=k\cdot\tau(G_\Gamma,[v]).$$
\end{restatable}

\noindent Lastly, when there are no fixed vertices and no invertible edges, we show there are no invariant spanning trees:

\begin{restatable}{theorem}{thirdthm}\label{thm: no fixed or inverted}
    Given a graph $G$ and a subgroup $\Gamma$ of $\Aut(G)$ which fixes no vertices and has no invertible edges, $\ttau(G,\Gamma)=0$.
\end{restatable}

As a corollary to Theorems \ref{thm: fixed} and \ref{thm: inverted edge}, we recover a result from Kano and Sakamoto in \cite{kano1990spanning} detailing necessary and sufficient conditions for the existence of invariant spanning trees in a given graph. To the authors' knowledge, Kano and Sakamoto's work is the only other direct treatment of invariant spanning trees at this time, apart from an unrelated use of the same terminology in ~\cite{shepelevtseva2019invariant}, where they study quadratic Thurston maps.

As an application of these theorems, we enumerate the number of invariant spanning trees for graphs up to 10 vertices. Through various examples, we also highlight a number of results about counts of invariant spanning trees for a number of families of graphs.

\subsection*{Statement of AI Usage:}

Initial versions of the code to enumerate invariant spanning trees were written by hand, with the final versions being edited with AI tools (Gemini Neon) to debug and optimize.

\section{Definitions and Constructions}\label{sec: definitions and examples}

We begin by establishing notation and conventions which will be used throughout this paper.

\begin{itemize}
    \item For a graph $G$ we let $V(G)$ be its vertex set and $E(G)$ be its edge set. Unless otherwise stated, $G$ is assumed to be a simple connected graph,
    \item $\{v,w\}$ is an undirected edge,
    \item $(v,w)$ is a directed edge from $v$ to $w$,
    \item $[v]$ is the equivalence class of vertices in the $\Gamma$-orbit of $v$,
    \item $[\{v,w\}]$ is the equivalence class of edges in the $\Gamma$-orbit of $\{v,w\}$,
    \item $\tau(G)$ is the number of spanning trees of $G$,
    \item $\tau(G,v)$ is the number of directed spanning trees of $G$ rooted at $v$,
    \item $(G,\Gamma)$ is a graph $G$ with a subgroup $\Gamma$ of $\Aut(G)$.
\end{itemize}

Additionally, we use \textit{directed tree} to refer to an arborescence. That is, a tree with directed edges so that every node has in-degree 1 except for the root, which has in-degree 0.

\subsection{Constructing $G_\Gamma$}\label{sec:construction-G-gamma}

The primary way we count invariant spanning trees of a graph $(G,\Gamma)$ is by passing to a directed graph $G_\Gamma$ where we can use Kirchhoff's matrix theorem for directed multigraphs, also called Tutte's Matrix-Tree theorem~\cite{tutte2001graph}. 
\begin{theorem}[Tutte's Matrix-Tree Theorem]\label{thm:tutte}
    Let $G = (V,E)$ be a directed multigraph with $V = \{v_1, v_2, \ldots, v_n\}$ and let $L_{in} = D_{in}-A$ be the in-degree Laplacian matrix of $G$ where $D_{in}$ is the in-degree matrix of $G$ and $A$ is the adjacency matrix of $G$. The number of directed spanning trees rooted at a vertex $v_i$ is given by $\det(L_{in}[i])$, where $L_{in}[i]$ is the in-Laplacian matrix with row and column $i$ removed. 
\end{theorem}

We start by considering $G/\Gamma$, the usual quotient graph. This is a, possibly non-simple, graph with 
$$V(G/\Gamma)=\{[v]:[v] \textnormal{ is the orbit of } v\in V(G) \textnormal{ under } \Gamma\}$$
and 
$$E(G/\Gamma)=\{\{[v],[u]\}: [\{v,u\}] \textnormal{ is the orbit of } \{v,u\}\in E(G)\textnormal{ under } \Gamma\},$$ i.e. the graph obtained by identifying all vertices in an orbit and all edges in an orbit. We note that $E(G/\Gamma)$ is a multiset as there might be multiple distinct edges between the same vertex orbits.

From here, we construct $G_\Gamma$ by taking the vertices of $G/\Gamma$ and adding directed edges by considering the orbit sizes of the vertices and edges. These directed edges will correspond to edge orbits that contain no cycles and \textit{could} be part of an invariant spanning tree. Specifically,
\begin{equation}\label{eq:edges}
    E(G_\Gamma)= \{([v],[w]):\{[v],[w]\}\in E(G/\Gamma) \textnormal{ and } |[v]|\leq|[\{v,w\}]|= |[w]|\},
\end{equation}
where $E(G_\Gamma)$ is a multiset. If the inequality is met as an equality, then we include both directed edges. If this inequality is not met, then we do not include the corresponding directed edge to $G_\Gamma$. Note that if the number of edges in $|[\{v,w\}]|$ is larger than the number of vertices in $[w]$ then there exists a cycle within the edges of $|[\{v,w\}]|$. The case where $|[\{v,w\}]|$ is smaller than the number of vertices in $|[v]|$ is not possible, since not all vertices would be connected. 
    

In Section~\ref{sec: primary results} we will show in detail how we use this directed graph to count the number of invariant spanning trees for a given graph. 




\subsection{Examples}
The following examples construct $G_\Gamma$ for a selection of graphs and their automorphism groups. These constructions will be used in later examples where we count the number of invariant spanning trees of the given graphs.

\begin{example}\label{ex:paw}

Let $G$ be the paw graph, shown in Figure~\ref{fig:paw}, and let $\Gamma = \Aut(G)=\Z_2$. The vertices $v_1$ and $v_2$ are fixed and $\Aut(G)$ swaps $v_3$ and $v_4$. Therefore, edge $\{v_3, v_4\}$ is an invertible edge. Following the algorithm presented in the previous section, we first find $G/\Gamma$, shown in Figure~\ref{fig:paw_mod_gamma}. Next we assign a weight to each vertex and each edge which corresponds to the size of the orbit (Figure~\ref{fig:paw_weights}). Finally, using these weights, we assign directed edges as in equation~{(\ref{eq:edges})} to obtain the graph $G_\Gamma$, shown in Figure~\ref{fig:G-gamma-paw}.

\begin{figure}[h]
\begin{subfigure}{0.45\textwidth}
    \centering
    \begin{tikzpicture}
        \Vertex[x=0,y=0,size=0.2,color=black, label=$v_1$, position=above]{1}
        \Vertex[x=2,y=0,size=0.2,color=black, label=$v_2$, position = above]{2}
        \Vertex[x=4,y=1,size=0.2,color=black, label=$v_3$, position = right]{3}
        \Vertex[x=4,y=-1,size=0.2,color=black, label=$v_4$, position = right]{4}
        \Edge(1)(2)
        \Edge(2)(3)
        \Edge(3)(4)
        \Edge(2)(4)
    \end{tikzpicture}
    \caption{The paw graph, $G$.}
    \label{fig:paw}
    \end{subfigure}
    \hfill
    \begin{subfigure}{0.45\textwidth}
    \centering
    \begin{tikzpicture}
        \Vertex[x=0,y=0,size=0.2,color=black, label=${[v_1]}$, position=above]{1}
        \Vertex[x=2,y=0,size=0.2,color=black, label=${[v_2]}$, position=above]{2}
        \Vertex[x=4,y=0,size=0.2,color=black, label=${[v_3]}$, position=above]{3}
        \Edge(1)(2)
        \Edge(2)(3)
        \Edge(3)(3)
    \end{tikzpicture}
    \caption{$G/\Gamma$.}
    \label{fig:paw_mod_gamma}
    \end{subfigure}
    \hfill 
    \\
    
    \begin{subfigure}{0.45\textwidth}
    \centering
    \begin{tikzpicture}
        \Vertex[x=0,y=0,size=0.2,color=black, label=$1$, position=above]{1}
        \Vertex[x=2,y=0,size=0.2,color=black, label=$1$, position=above]{2}
        \Vertex[x=4,y=0,size=0.2,color=black, label=$2$, position=above]{3}
        \Edge[label=2](1)(2)
        \Edge[label=2](2)(3)
        \Edge[label=1, position=right](3)(3)
    \end{tikzpicture}
    \caption{$G/\Gamma$ with weights of vertices and edges correspond to orbit sizes.}
    \label{fig:paw_weights}
\end{subfigure}
    \begin{subfigure}{0.45\textwidth}
    \centering
    \begin{tikzpicture}
        \Vertex[x=0,y=0,size=0.2,color=black, label=${[v_1]}$, position=above]{1}
        \Vertex[x=2,y=0,size=0.2,color=black, label=${[v_2]}$, position=above]{2}
        \Vertex[x=4,y=0,size=0.2,color=black, label=${[v_3]}$, position=above]{3}
        \Edge[Direct](1)(2)
        \Edge[Direct](2)(1)
        \Edge[Direct](2)(3)
    \end{tikzpicture}
    \vspace{2em}
    \caption{$G_\Gamma$.}
    \label{fig:G-gamma-paw}
\end{subfigure}
\caption{Construction of $G_\Gamma$ for Example~\ref{ex:paw}, the paw graph.}
\end{figure}
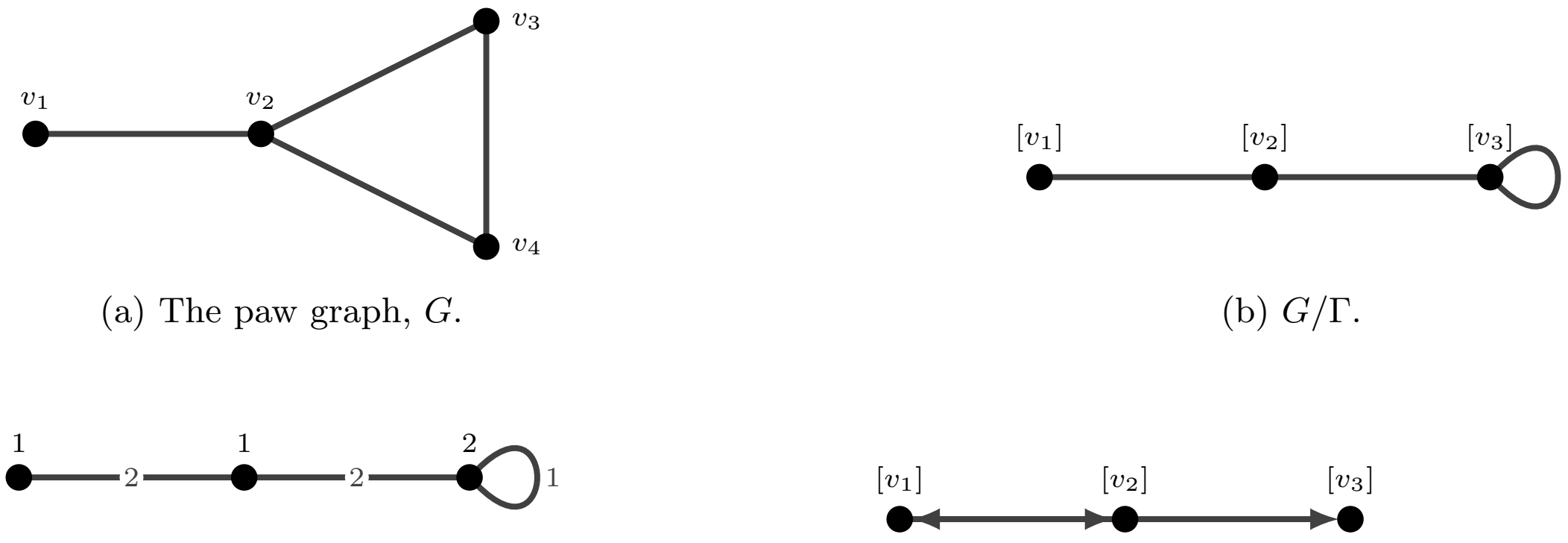

Notice that the invertible edge becomes a loop in $G/\Gamma$ and is not a part of $G_{\Gamma}$ because it doesn't satisfy the property $|[v]| \le |[\{v,w\} ]| = |[w]|$. This will be relevant when we prove Theorem~\ref{thm: inverted edge}.

\end{example}

In the depictions of graphs in the following examples, we omit vertex labels to simplify the figures.

\begin{example}\label{ex:palette}


Let $G$ be the graph shown in Figure~\ref{fig:palette}. We again have that $\Gamma = \Aut(G) = \Z_2$. Following the same steps as in the previous example, we first find $G/\Gamma$ (Figure~\ref{fig:palette-bar}), then assign weights to each vertex and edge associated with the corresponding orbit sizes (Figure~\ref{fig:palette-weights}), and finally we generate $G_\Gamma$ shown in Figure~\ref{fig:palette-g-gamma}.

\begin{figure}[h]
\begin{subfigure}{0.45\textwidth}
    \centering
    \includegraphics[height=50pt]{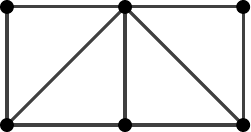}
    \caption{The graph $G$.}
    \label{fig:palette}
    \end{subfigure}
    \hfill
    \begin{subfigure}{0.45\textwidth}
    \centering
    \includegraphics[height=50pt]{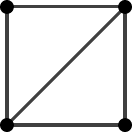}
    \caption{$G/\Gamma$.}
    \label{fig:palette-bar}
    \end{subfigure}
    \hfill 
    \\
    
    \begin{subfigure}{0.45\textwidth}
    \centering
    \includegraphics[height=55pt]{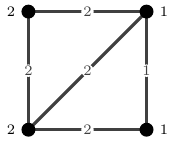}
    \caption{$G/\Gamma$ with weights of vertices and edges corresponding to orbit sizes.}
    \label{fig:palette-weights}
\end{subfigure}
    \begin{subfigure}{0.45\textwidth}
    \centering
    \includegraphics[height=50pt]{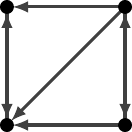}
    \caption{$G_\Gamma$.}
    \label{fig:palette-g-gamma}
\end{subfigure}
\caption{Construction of $G_\Gamma$ for Example~\ref{ex:palette}.}
\end{figure}
    
\end{example}

\begin{example}\label{ex:double-edges}
Let $G$ be the graph shown in Figure~\ref{fig:double-edge}. We have that $\Gamma = \Aut(G) = \Z_2 \oplus \Z_2 \oplus \Z_2$. This graph has two invertible edges which again become loops and are dropped when we build the graph $G_\Gamma$. In this example we note that $G_\Gamma$ is a directed multi graph, as there are multiple directed edges that connect the same two vertices. Each of these edges represents a different edge orbit that connects the same two vertices and could be a part of an invariant spanning tree. 

    \begin{figure}
        \begin{subfigure}{0.45\textwidth}
    \centering
    \begin{tikzpicture}
        \Vertex[x=0,y=0,size=0.2,color=black,]{1}
        \Vertex[x=0,y=1,size=0.2,color=black]{2}
        \Vertex[x=1,y=0,size=0.2,color=black]{3}
        \Vertex[x=1,y=1,size=0.2,color=black]{4}
        \Vertex[x=2,y=0,size=0.2,color=black]{5}
        \Vertex[x=2,y=1,size=0.2,color=black]{6}
        \Edge(1)(2)
        \Edge(1)(3)
        \Edge(2)(4)
        \Edge(4)(3)
        \Edge(3)(6)
        \Edge(5)(4)
        \Edge(3)(5)
        \Edge(4)(6)
        \Edge[bend=-65](1)(5)
        \Edge[bend=65](2)(6)
    \end{tikzpicture}
    \caption{The graph $G$.}
    \label{fig:double-edge}
    \end{subfigure}
    \hfill
    \begin{subfigure}{0.45\textwidth}
    \centering
    \begin{tikzpicture}
        \Vertex[x=0,y=0,size=0.2,color=black,]{1}
        \Vertex[x=1,y=0,size=0.2,color=black]{2}
        \Vertex[x=2,y=0,size=0.2,color=black]{3}
        \Edge(1)(2)
        \Edge(2)(3)
        \Edge[loopposition=270](1)(1)
        \Edge[loopposition=270](2)(2)
        \Edge[bend=-45](2)(3)
        \Edge[bend=75](1)(3)
    \end{tikzpicture}
    \caption{$G/\Gamma$.}
    \label{fig:double-edge_mod_gamma}
    \end{subfigure}
    \hfill 
    \\

            \begin{subfigure}{0.45\textwidth}
    \centering
    \begin{tikzpicture}
        \Vertex[x=0,y=0,size=0.2,color=black,label=2, position=left]{1}
        \Vertex[x=1,y=0,size=0.2,color=black,label=2, position=above]{2}
        \Vertex[x=2,y=0,size=0.2,color=black,label=2, position=right]{3}
        \Edge[label=2](1)(2)
        \Edge[label=2](2)(3)
        \Edge[label=1, loopposition=270](1)(1)
        \Edge[label=1, loopposition=270](2)(2)
        \Edge[bend=-45,label=2](2)(3)
        \Edge[bend=75,label=2](1)(3)
    \end{tikzpicture}
    \caption{$G/\Gamma$ with weights of vertices and edges corresponding to orbit sizes.}
    \label{fig:double-edge-weights}
    \end{subfigure}
    \hfill
    \begin{subfigure}{0.45\textwidth}
    \centering
    \begin{tikzpicture}
        \Vertex[x=0,y=0,size=0.2,color=black]{1}
        \Vertex[x=1,y=0,size=0.2,color=black]{2}
        \Vertex[x=2,y=0,size=0.2,color=black]{3}
        \Edge[Direct](1)(2)
        \Edge[Direct](2)(3)
        \Edge[Direct](3)(2)
        \Edge[Direct](2)(1)
        \Edge[bend=-45,Direct](2)(3)
        \Edge[bend=75,Direct](1)(3)
        \Edge[bend=-45,Direct](3)(2)
        \Edge[bend=75,Direct](3)(1)
    \end{tikzpicture}
    \caption{$G_\Gamma$.}
    \label{fig:double-edges-gamma}
    \end{subfigure}
    \hfill 
    \\
        
        \caption{Construction of $G_\Gamma$ for Example~\ref{ex:double-edges}.}
        \label{fig:placeholder}
    \end{figure}
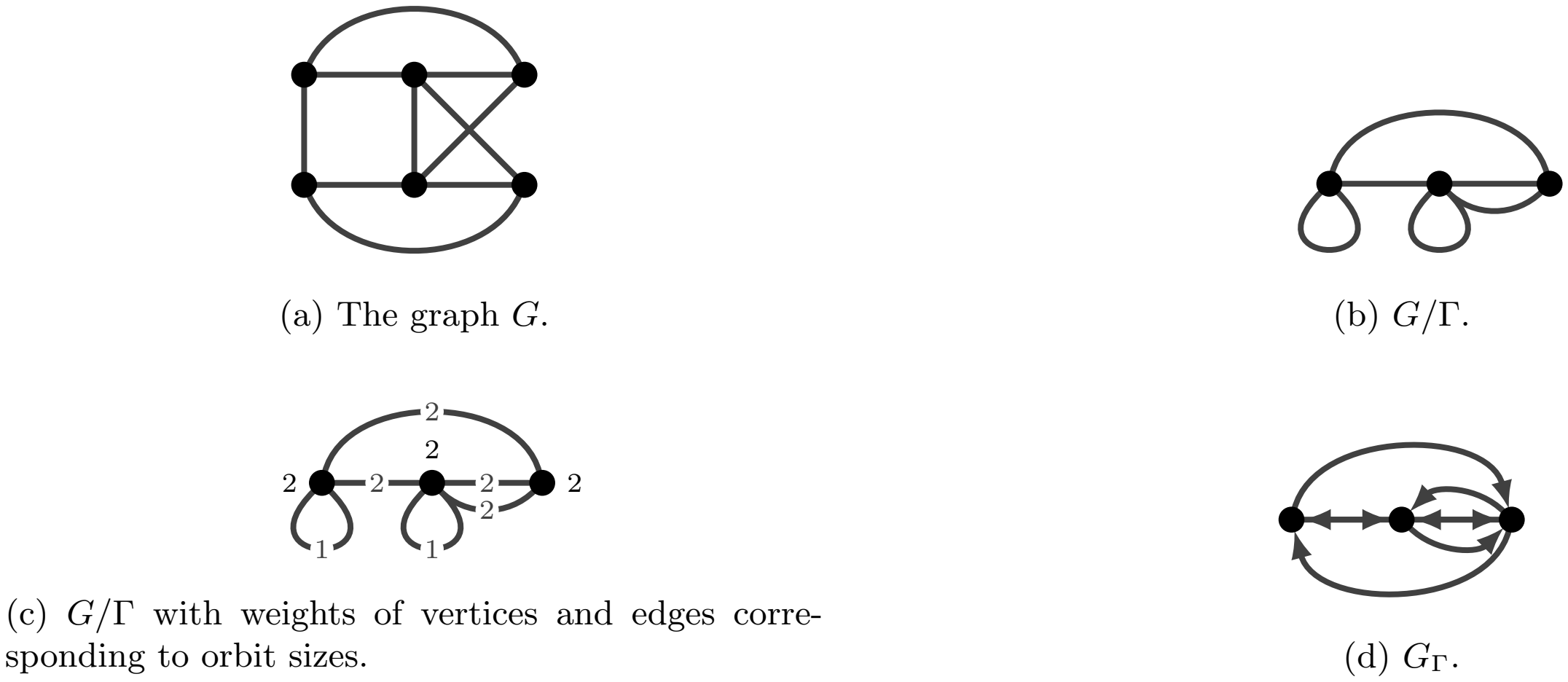
\end{example}

\section{Primary Definitions and Results}\label{sec: primary results} 

We now formally define the count of invariant spanning trees for a graph with symmetry, explore a few introductory examples, and prove our primary results.

\begin{definition}
    For a graph $G$ and a subgroup $\Gamma$ of $\Aut(G)$, $\ttau(G,\Gamma)$ is the number of $\Gamma$-invariant spanning trees of $G$. If $\Gamma = \Aut(G)$, we write $\ttau(G)$.
\end{definition}

We can calculate $\ttau(G,\Gamma)$ explicitly for small graphs by tabulating the invariant spanning trees by inspection.

\begin{example}
    In Example~\ref{ex:paw} we describe the construction of $G_\Gamma$ for the paw graph. This is a very simple graph and by inspection we can see that it only has one invariant spanning tree, shown in Figure~\ref{fig:paw-tree}.
    
    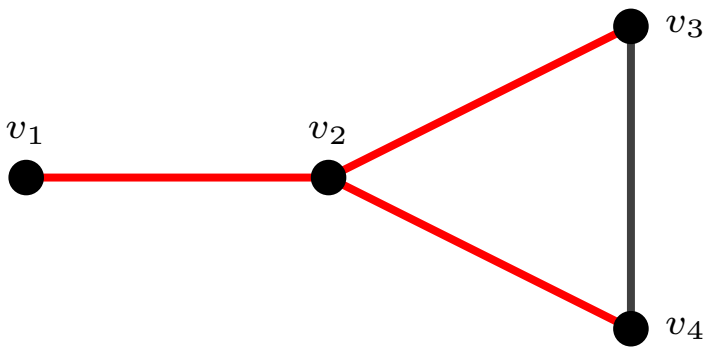
\begin{figure}[h]
        \centering
        \begin{tikzpicture}
        \Vertex[x=0,y=0,size=0.2,color=black, label=$v_1$, position=above]{1}
        \Vertex[x=2,y=0,size=0.2,color=black, label=$v_2$, position = above]{2}
        \Vertex[x=4,y=1,size=0.2,color=black, label=$v_3$, position = right]{3}
        \Vertex[x=4,y=-1,size=0.2,color=black, label=$v_4$, position = right]{4}
        \Edge[color=red](1)(2)
        \Edge[color=red](2)(3)
        \Edge(3)(4)
        \Edge[color=red](2)(4)
    \end{tikzpicture}
        \caption{Invariant spanning tree for the paw graph highlighted in red. }
        \label{fig:paw-tree}
    \end{figure}
\end{example}

\begin{example}
    In Example~\ref{ex:palette} we describe the construction of $G_\Gamma$ for the graph shown in Figure~\ref{fig:palette}. Again, by inspection we can list all invariant spanning trees of the graph. They are highlighted in Figure~\ref{fig:palette-trees}.

    \begin{figure}[h]
        \centering
        \begin{tikzpicture}
            \Vertex[x=0,y=0,size=0.2,color=black]{1}
            \Vertex[x=0,y=1,size=0.2,color=black]{2}
            \Vertex[x=1,y=1,size=0.2,color=black]{3}
            \Vertex[x=1,y=0,size=0.2,color=black]{4}
            \Vertex[x=2,y=1,size=0.2,color=black]{5}
            \Vertex[x=2,y=0,size=0.2,color=black]{6}
            \Edge[color=red](1)(2)
            \Edge(2)(3)
            \Edge[color=red](3)(4)
            \Edge(1)(4)
            \Edge[color=red](1)(3)
            \Edge[color=red](5)(6)
            \Edge(4)(6)
            \Edge[color=red](3)(6)
            \Edge(3)(5)
        \end{tikzpicture}
        \hspace{1em}
        \begin{tikzpicture}
            \Vertex[x=0,y=0,size=0.2,color=black]{1}
            \Vertex[x=0,y=1,size=0.2,color=black]{2}
            \Vertex[x=1,y=1,size=0.2,color=black]{3}
            \Vertex[x=1,y=0,size=0.2,color=black]{4}
            \Vertex[x=2,y=1,size=0.2,color=black]{5}
            \Vertex[x=2,y=0,size=0.2,color=black]{6}
            \Edge(1)(2)
            \Edge[color=red](2)(3)
            \Edge[color=red](3)(4)
            \Edge(1)(4)
            \Edge[color=red](1)(3)
            \Edge(5)(6)
            \Edge(4)(6)
            \Edge[color=red](3)(6)
            \Edge[color=red](3)(5)
        \end{tikzpicture}
        \hspace{1em}
        \begin{tikzpicture}
            \Vertex[x=0,y=0,size=0.2,color=black]{1}
            \Vertex[x=0,y=1,size=0.2,color=black]{2}
            \Vertex[x=1,y=1,size=0.2,color=black]{3}
            \Vertex[x=1,y=0,size=0.2,color=black]{4}
            \Vertex[x=2,y=1,size=0.2,color=black]{5}
            \Vertex[x=2,y=0,size=0.2,color=black]{6}
            \Edge(1)(2)
            \Edge[color=red](2)(3)
            \Edge[color=red](3)(4)
            \Edge[color=red](1)(4)
            \Edge(1)(3)
            \Edge(5)(6)
            \Edge[color=red](4)(6)
            \Edge(3)(6)
            \Edge[color=red](3)(5)
        \end{tikzpicture}
        \hspace{1em}
        \begin{tikzpicture}
            \Vertex[x=0,y=0,size=0.2,color=black]{1}
            \Vertex[x=0,y=1,size=0.2,color=black]{2}
            \Vertex[x=1,y=1,size=0.2,color=black]{3}
            \Vertex[x=1,y=0,size=0.2,color=black]{4}
            \Vertex[x=2,y=1,size=0.2,color=black]{5}
            \Vertex[x=2,y=0,size=0.2,color=black]{6}
            \Edge[color=red](1)(2)
            \Edge[color=red](2)(3)
            \Edge[color=red](3)(4)
            \Edge(1)(4)
            \Edge(1)(3)
            \Edge[color=red](5)(6)
            \Edge(4)(6)
            \Edge(3)(6)
            \Edge[color=red](3)(5)
        \end{tikzpicture}
        \hspace{1em}
        \begin{tikzpicture}
            \Vertex[x=0,y=0,size=0.2,color=black]{1}
            \Vertex[x=0,y=1,size=0.2,color=black]{2}
            \Vertex[x=1,y=1,size=0.2,color=black]{3}
            \Vertex[x=1,y=0,size=0.2,color=black]{4}
            \Vertex[x=2,y=1,size=0.2,color=black]{5}
            \Vertex[x=2,y=0,size=0.2,color=black]{6}
            \Edge[color=red](1)(2)
            \Edge(2)(3)
            \Edge[color=red](3)(4)
            \Edge[color=red](1)(4)
            \Edge(1)(3)
            \Edge[color=red](5)(6)
            \Edge[color=red](4)(6)
            \Edge(3)(6)
            \Edge(3)(5)
        \end{tikzpicture}
        \caption{Invariant spanning trees for graph in Example~\ref{ex:palette} highlighted in red.}
        \label{fig:palette-trees}
    \end{figure}
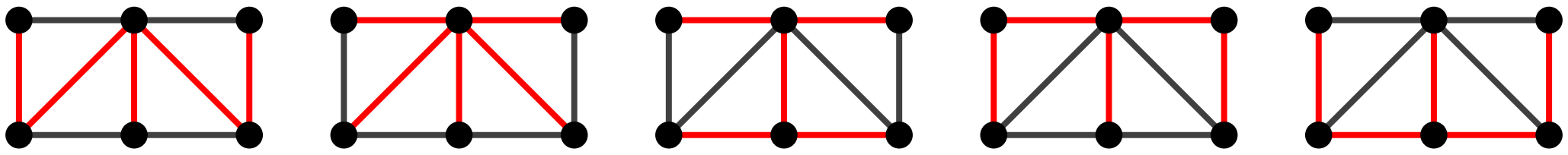
\end{example}
The graph in Example~\ref{ex:double-edges} is a bit more complex and may not be as easy to list all invariant spanning trees by inspection. We now discuss our main results that will allow us to generate and count the number of invariant spanning trees for any graph $G$. 

In order to efficiently calculate $\ttau(G,\Gamma)$ for arbitrary graphs, we first note an important result about symmetries of trees. Recall that the \textit{center} of a graph is the collection of vertices with minimal eccentricity, where the eccentricity of a vertex $v$ is the maximal distance from $v$ to any other node. The centers of trees are particularly simple, as well as useful for studying invariant trees.

\begin{theorem}{\cite{jordan1869assemblages}}\label{thm: centers}
    A tree has either a single center or two centers connected by an edge.
\end{theorem}

\begin{figure}[h]
    \begin{subfigure}{0.45\textwidth}
    \centering
        \begin{tikzpicture}
        \Vertex[x=0.25,y=0,size=0.2,color=red]{1}
        \Vertex[x=1,y=-0.5,size=0.2,color=black]{2}
        \Vertex[x=-0.5,y=-0.5,size=0.2,color=black]{3}
        \Vertex[x=-1,y=-1,size=0.2,color=black]{4}
        \Vertex[x=0,y=-1,size=0.2,color=black]{5}
        \Vertex[x=1.5,y=-1,size=0.2,color=black]{6}
        \Vertex[x=0.5,y=-1,size=0.2,color=black]{7}
        \Edge(1)(2)
        \Edge(1)(3)
        \Edge(3)(5)
        \Edge(2)(6)
        \Edge(3)(4)
        \Edge(2)(7)
    \end{tikzpicture}
    \caption{Tree with one center.}
    \end{subfigure}
    \begin{subfigure}{0.45\textwidth}
    \centering
    \begin{tikzpicture}
        \Vertex[x=0,y=0,size=0.2,color=red]{1}
        \Vertex[x=0.5,y=0,size=0.2,color=red]{2}
        \Vertex[x=-0.5,y=-0.5,size=0.2,color=black]{3}
        \Vertex[x=-1,y=-1,size=0.2,color=black]{4}
        \Vertex[x=0,y=-1,size=0.2,color=black]{5}
        \Vertex[x=1,y=-0.5,size=0.2,color=black]{6}
        \Vertex[x=1.5,y=-1,size=0.2,color=black]{7}
        \Vertex[x=0.5,y=-1,size=0.2,color=black]{8}
        \Edge(1)(2)
        \Edge(1)(3)
        \Edge(3)(5)
        \Edge(2)(6)
        \Edge(1)(4)
        \Edge(6)(7)
        \Edge(8)(6)
    \end{tikzpicture}
    \caption{Tree with 2 centers.}
    \end{subfigure}

\end{figure}

We recall from the Introduction that an \textit{invertible edge} is an edge in $G$ which is fixed by $\Gamma$, but has its end-nodes swapped by some element of $\Gamma$. From here, we are immediately able to prove Theorem \ref{thm: no fixed or inverted}.

\thirdthm*
\begin{proof}
    We will prove this by contrapositive. Suppose $\ttau(G,\Gamma)\neq 0$, we will show that $G$ must have a fixed vertex or an invertible edge. Since $\ttau(G,\Gamma)\neq 0$, $G$ has a $\Gamma$-invariant spanning tree $T$. By Theorem \ref{thm: centers}, $T$ has either one center or two centers connected by an edge. If $T$ has one center, then it must be fixed under all automorphisms of $\Gamma$, else it would need to be taken to another center of $T$. Similarly, if $T$ has two centers, they must either be fixed or taken to each other. Thus, $T$, and therefore $G$, must have either a fixed vertex or an invertible edge.
\end{proof}

We now shift our attention to the case when there is at least one fixed vertex. In this case, we show that there is a bijection between invariant spanning trees of $G$ and directed spanning trees of $G_\Gamma$ when the root is a fixed vertex. To do this, we first define a map  $\theta: \widetilde{\mathcal{T}}(G,\Gamma) \to \mathcal{T} (G_\Gamma,[v])$ from the set of $\Gamma$-invariant spanning trees of a graph $G$, denoted $\widetilde{\mathcal{T}}(G,\Gamma)$, to the set of directed spanning trees of $G_\Gamma$ rooted at $[v]$.

Let $T$ be an invariant spanning tree of $G$. We will impose a direction on the edges of $T$ by rooting the tree at vertex $v$ and orienting all edges away from $v$. This gives a directed spanning tree $\Vec{T}$ rooted at $v$. Since $v$ is a fixed vertex, distances from $v$ in $T$ are preserved by all elements of $\Gamma$, and therefore $\Vec{T}$ is $\Gamma$-invariant as a directed tree.

We now map $\Vec{T}$ to a subgraph of $G_\Gamma$. For every vertex $x$ in $T$, we map it to its corresponding orbit $[x]$ in $G_\Gamma$. For a directed edge $(x,y) \in E(\Vec{T})$ along with all edges in the same orbit as $(x,y)$, we map these edges to the edge orbit $([x], [y]) = [(x,y)]$.

\begin{lemma}\label{lem:well-defined}
    The map $\theta$ is well-defined. 
\end{lemma}

\begin{proof}

    We first show that $\theta(T)$ is well defined on the vertices and edges of $T$. This is immediately true for vertices. For edges, $\theta$ is well defined if $(x,y)$ being an edge of $\Vec{T}$ implies $([x],[y])$ is an edge of $G_\Gamma$. Suppose $(x,y)$ is an edge of $\Vec{T}$. For $([x],[y])$ to be an edge of $G_\Gamma$, we must have that $|[x]|\leq|[(x,y)]|= |[y]|$. 

    Since $\Vec{T}$ is a directed tree rooted at vertex $v$ which is $\Gamma$-invariant, every vertex $y\neq v$ has in-degree 1 corresponding to the edge $(x,y)$. Similarly, every vertex in the orbit $[y]$ has in-degree 1 and the incoming edges make up the orbit  $[(x,y)]$. Therefore, $|[(x,y)]|=|[y]|$. The fact that $|[x]|\leq |[(x,y)]|$ follows immediately as every vertex in the orbit of $x$ has at least one out-going edge in the orbit of $(x,y)$. Thus, $|[x]|\leq|[(x,y)]|= |[y]|$.

    This means that $T_\Gamma=\theta(T)$ is a subgraph of $G_\Gamma$. We now show that it is a directed spanning tree. To do this we show that $T_\Gamma$ is connected and every node of $T_\Gamma$ has in-degree 1, except one node with in-degree 0. We first show that $T_\Gamma$ is connected (ignoring direction). Let $[x]\in V(T_\Gamma)$, we will show there is a path from $[v]$ to $[x]$ in $T_\Gamma$. Since $\vec{T}$ is an invariant spanning tree of $G$ rooted at $v$ (directed away from $v$) there is a directed path $P$ from $v$ to $x$ in $\vec{T}$. Therefore the orbit of the path gets mapped to a path in $T_\Gamma$ connecting $[v]$ to $[x]$. 
    
    Now we see that every node has in degree 1 except for one node with in-degree 0. Since $\theta$ maps $[(v,x)]$ to $([v],[x])$, $[v]$ (where $v$ is the root of $\Vec{T}$) has in-degree 0 in $T_\Gamma$. Let $[x]\neq [v]$ be any other node in $T_\Gamma$. Then $x$ has in-degree 1 in $\Vec{T}$, as did every other vertex in $[x]$. Therefore, there is a unique edge pointing to $[x]\in T_\Gamma$, specifically the image of the orbit of the single edge pointing to $x$ in $\Vec{T}$. Thus, every vertex except $[v]\in V(T_\Gamma)$ has in-degree 1.

\end{proof}

Now that we have that $\theta$ is a well defined map, we show that it is also a bijection between invariant spanning trees of $G$ and directed spanning trees of $G_\Gamma$.

\begin{lemma}\label{lem:bijection}
    The map $\theta$ is a bijection.
\end{lemma}

\begin{proof}
     First we show that it is injective. Let $T_1$ and $T_2$ be distinct invariant spanning trees of $G$. If there is an edge in $T_1$ that is not in $T_2$ then the full orbit of that edge is in $T_1$ and no edge in the orbit is in $T_2$. This implies the quotient of $T_1$ is distinct from the quotient of $T_2$ meaning the mapping is injective.

    To see that the mapping is surjective suppose there is a directed spanning tree $\widetilde{T}$ in $G_\Gamma$. We will show there is an invariant spanning tree $T$ in $G$ with quotient $\widetilde{T}$. We proceed by induction on nodes of $\widetilde{T}$. Begin with $\widetilde{T}_0$ being the empty tree with vertex $[v]$, where $v$ is a fixed vertex of $G$. This tree lifts to an invariant tree in $G$, namely the tree with the single vertex $v$. Now suppose $\widetilde{T}_n$ is a directed tree in $G_\Gamma$ with $n$ nodes containing $[v]$ which lifts to an invariant tree $T_n$. Let $[y]$ be a node not in $\widetilde{T}_n$ which has a directed edge $([x],[y])$ in $\widetilde{T}$ connecting it to $\widetilde{T}_n$. By the way the directions were constructed for $G_\Gamma$, this implies $|[x]|\leq |[\{x,y\}]| = |[y]|$. 
    
    Let $T_{n+1}$ be the tree $T_n$ union $[y]$. Then $|V(T_{n+1})|$ = $|V(T_n)|+|[y]|$ and $|E(T_{n+1})|=|E(T_n)|+|[y]|$. Since $T_n$ was a tree this means $|E(T_n)| = |V(T_n)|-1$ and since $|[\{x,y\}]|= |[y]|$, then every vertex in $[y]$ is incident to exactly one edge in $[(x,y)]$. Then $|E(T_{n+1})|=|V(T_n)| -1 + |[y]| = |V(T_{n+1})|-1$. Since $T_n$ is connected, and every vertex in $[y]$ is adjacent to a vertex in $[x]$, then $T_{n+1}$ is also connected and so $T_{n+1}$ is a tree. The tree is also necessarily invariant as the additional nodes and edges we've added are both full orbits. By induction this means that $\widetilde{T}$ lifts to an invariant spanning tree of $G$.

    Therefore, the mapping is a bijection, completing the proof.
\end{proof}

It follows immediately from Lemmas~\ref{lem:well-defined} and \ref{lem:bijection} that the following theorem is true. 
\firstthm*

As a corollary to this theorem, we also get a simple condition for a graph to have no invariant spanning trees. 

\begin{corollary}\label{cor:disconnected}
    Let $G$ be a graph and let $\Gamma$ be a subgroup of $\Aut(G)$. Then, $\ttau(G,\Gamma) = 0$ if $\fix(G) \neq \emptyset$ and the subgraph induced by $\fix(G)$ is not connected. 
\end{corollary}

This corollary is true given that we find trees of $G_\Gamma$ rooted at a fixed vertex $[v]$. If the subgraph induced by $\fix(G)$ is disconnected, then every path connecting two fixed vertices $v$ and $w$ contains at least one vertex with orbit size greater than 1, preventing any directed path from $[v]$ to $[w]$ in $G_\Gamma$. Thus, there is no directed rooted tree for $G_\Gamma$, and therefore no invariant spanning trees of $G$. 

Lastly, we prove the final case, when there are invertible edges and no fixed vertices.

\secondthm*
\begin{proof}
    Suppose $G$ has invertible edges $E'=\{e_1,\dots,e_k\}$ and no fixed vertices. By Theorem \ref{thm: centers}, an invariant spanning tree for $G$ must then have two centers connected by one of the invertible edges $e_i$, and contain no other $e_j$, $j \neq i$. 

    We construct a new graph $G_i$ from $G$ by inserting a vertex $x_i$ in the invertible edge $e_i = \{v_i,w_i\}$ in $G$. The only difference between $G$ and $G_i$ is the removal of the edge $\{v_i,w_i\}$ and the addition of the vertex $x_i$ and edges $\{v_i,x_i\}$ and $\{x_i,w_i\}$. Then, we define $\Gamma_i$ to be the subgroup of $\Aut(G_i)$ obtained by extending every automorphism in $\Gamma$ to an automorphism in $\Aut(G_i)$ as follows. To every $\rho\in \Gamma$ we associate a unique automorphism $\rho_i\in \Aut(G_i)$ by defining $\rho_i$ so that $\rho_i|_{G_i-\{x_i\}}=\rho|_{G-\{e_i\}}$ and $\rho_i(x_i)=x_i$. This means that $x_i$ is the unique fixed vertex in $(G_i, \Gamma_i)$. Then, the set of $\Gamma$ invariant spanning trees of $G$ which contain the edge $e_i$ is in bijection with the set of $\Gamma_i$ invariant spanning trees of $G_i$, a tree in $G_i$ being exactly a tree from $G$ with a node inserted in $e_i$. Therefore, since every invariant spanning tree of $G$ has exactly one invertible edge, we have:

    $$\widetilde{\tau}(G, \Gamma)=\sum_{i=1}^k \widetilde{\tau}(G_i, \Gamma_i).$$
    
    Applying Theorem \ref{thm: fixed} we have that $\widetilde{\tau}(G_i, \Gamma_i)=\tau({G_i}_{\Gamma_i},[x_i])$ meaning

    $$\widetilde{\tau}(G, \Gamma)=\sum_{i=1}^k \tau({G_i}_{\Gamma_i},[x_i]).$$

    Now we show that $\tau({G_i}_{\Gamma_i},[x_i])=\tau(G_\Gamma,[v])$ for all $i$ and a vertex $v$ that is part of an invertible edge. The graph  ${G_i}_{\Gamma_i}$ is a directed graph that has a subgraph consisting of every node and edge except for $[x_i]$ and the  single directed edge connecting $[x_i]$ to $[v_i]$. Therefore, $\tau({G_i}_{\Gamma_i},[x_i])= \tau({G_i}_{\Gamma_i} - [x_i],[v_i])$ and $\tau({G_i}_{\Gamma_i} - [x_i],[v_i])= \tau(G_\Gamma,[v_i])$. 

    Finally, we will show that $\tau(G_\Gamma,[v_i])=\tau(G_\Gamma,[v_j])$ for all $i,j \in \{1, \dots, k\}$. To see this, begin by trying to construct a tree in $G_\Gamma$ rooted at $[v_i]$. For this tree to be a spanning tree, there must be a path from $[v_i]$ to $[v_j]$. Since both $v_i$ and $v_j$ are nodes on an invertible edge, they both have weight 2. Thus, to have a directed path between them, every intermediary edge and node must also have weight 2. Therefore, the path is bi-directed. Thus, a spanning tree rooted at $[v_i]$ is made up of two components: a spanning tree of the weight-2 subgraph and an independent choice of edges with weight strictly greater than 2. In this case, rooting the spanning tree at $[v_j]$ instead would have no distinction; i.e. $\tau(G_\Gamma,[v_i])=\tau(G_\Gamma,[v_j])$. In the case where $[v_i]$ and $[v_j]$ are not connected via a weight-2 path, then $\tau(G_\Gamma, [v_i]) = \tau(G_\Gamma, [v_j]) = 0$. Thus, letting $v=v_i$ for some $i$ and putting it all together we get:

    $$\widetilde{\tau}(G, \Gamma)=\sum_{i=1}^k \widetilde{\tau}(G_i, \Gamma_i)=\sum_{i=1}^k \tau({G_i}_{\Gamma_i},[x_i])=\sum_{i=1}^k\tau(G_\Gamma,[v_i])=\sum_{i=1}^k\tau(G_\Gamma,[v])=k\cdot\tau(G_\Gamma,[v])$$
     
\end{proof}

As a result of these theorems, we recover the main result from Kano and Sakamoto in~\cite{kano1990spanning}. We state this result using our notation as the following corollary. 

\begin{corollary}
    Let $G$ be a graph and let $\Gamma$ be a subgroup of $\Aut(G)$. Then $G$ has a $\Gamma$-invariant spanning tree if and only if one of the following two conditions is satisfied:
    \begin{enumerate}
        \item $\fix(G) \neq \emptyset$ and for $v \in \fix(G)$, $G_\Gamma$ has a directed spanning tree rooted at $[v]$, or

        \item $\fix(G) = \emptyset$ and there is at least one invertible edge $\{v,w\}$ such that $G_\Gamma$ has a directed spanning tree rooted at $[v]$.
    \end{enumerate}
\end{corollary}

We now use our results to count the number of invariant spanning trees of the graph in Example~\ref{ex:double-edges}. 

\begin{example}
Since this graph has two invertible edges, we apply Theorem~\ref{thm: inverted edge} using the graph $G_\Gamma$ in Figure~\ref{fig:double-edges-gamma}. We count the number of directed rooted trees of $G_\Gamma$ where the root is given by one of the vertices of an invertible edge. Labeling the vertices from left to right, the in-degree Laplacian matrix is given by
\[
L_{in} = \begin{bmatrix}
    2 & -1 & -1 \\
    -1 & 3 & -2 \\
    -1 & -2 & 3 
\end{bmatrix} \]

Using Theorem~\ref{thm:tutte}, we find the determinant of the cofactor of the Laplacian when we remove the first vertex.
\[L_{in}[1] = \begin{bmatrix}
    3 & -2 \\ -2 & 3 
\end{bmatrix} \qquad \det(L_{in}[1]) = 9 - 4 = 5
\]

Then, $\ttau(G) = 2 \cdot \tau(G_\Gamma, [v]) = 2 \cdot 5 = 10$. Note that we would have obtained the same answer if we calculated $\det(L_{in}[2])$ as the second vertex is the orbit of the vertices of another invertible edge.

\end{example}

\section{More Examples and Numerical Results}

We consider well-known families of graphs and compare the values of $\tau(G)$ and $\ttau(G)$ for each family. For all of these families we consider the graph $G$ with its full automorphism group $\Aut(G)$, unless stated otherwise.

\begin{example}[Tree graphs]\label{ex:tree} A graph $G$ that is a tree will have $\tau(G) = 1$. The automorphism group of $G$ may or may not be trivial, but in either case it is immediate that $\ttau(G) = 1$. 

As a sub-case of trees, the path graph, $P_n$, is a tree with $\Aut(P_n) =\mathbb{Z}_2$. Therefore, $\tau(P_n) = \ttau(P_n) = 1$ for all $n \ge 2$.
    
\end{example}

\begin{example}[Cycle graphs]\label{ex:cycle} The cycle graph, $C_n$, has $\Aut(C_n) = D_n$, the Dihedral group. Removing one edge from the cycle gives a spanning tree, therefore $\tau(C_n) = n$. By Theorem~\ref{thm: no fixed or inverted}, $\ttau(C_n) = 0$ since it has no fixed vertices or invertible edges. 

In the case where we consider a subgroup of the automorphism group, we may or may not have invariant spanning trees. For example, if $\Gamma$ is all possible rotations, we still get $\ttau(G,\Gamma) = 0$ since there are no fixed vertices or invertible edges. If we consider odd $n$ and $\Gamma$ to be a reflection such that one of the vertices is fixed, then $\ttau(C_n,\Gamma) = 1$. If $n$ is even, then fixing one vertex forces another vertex opposite of it to be fixed. By Corollary~\ref{cor:disconnected} since the fixed vertices are disconnected, then $\ttau(C_n,\Gamma)=0$. Still considering $n$ to be even, we can consider $\Gamma$ to be a reflection that does not fix any vertex. Then, we would have two invertible edges and $\ttau(C_n,\Gamma) = 2$.
\end{example}

\begin{example}[Complete graphs]\label{ex:complete} The complete graph, $K_n$, has $\Aut(K_n) = S_n$, the Symmetric group. Cayley's formula gives us the number of spanning trees in a complete graph: $\tau(K_n) = n^{n-2}$. By Theorem~\ref{thm: no fixed or inverted}, $\ttau(K_n) = 0$ for $n\ge 3$ since it has no fixed vertices or invertible edges. The case when $n=2$ we have $\ttau(K_2) =1$.

When we consider a subgroup of the automorphism group, then the value of $\ttau$ can be non-zero. Consider the subgroup $\Gamma = S_m$, where $ 2 \le m < n$, which acts transitively on $m$ vertices of $K_n$ (and $n-m$ vertices are fixed). The quotient graph $G_\Gamma$ consists of $K_{n-m}$ with bi directional edges since all these vertices are fixed, and one node, denoted by $[x]$, consisting of the $m$ nodes which were not fixed by $\Gamma$. Every vertex in the $K_{n-m}$ subgraph will have a directed edge pointing towards the node $[x]$. Therefore, a directed spanning tree of $G_\Gamma$ is made up of a spanning tree of $K_{n-m}$ along with one edge pointing towards $[x]$. Then, $$\ttau(K_n, S_m) = (n-m)^{n-m-2}(n-m) = (n-m)^{n-m-1}.$$

\end{example}

\begin{example}[Wheel graphs]\label{ex:wheel} 
When $n \in \{3,4\}$, the wheel graph, $W_n$, is isomorphic to the complete graph. Therefore, $\ttau(W_n) = 0$ for $n \in \{3,4\}$. When $n \ge 5$, the wheel graph on $n$ nodes has $\Aut(W_n) = D_{n-1}$. The graph has a fixed vertex with degree $n-1$ and the remaining $n-1$ vertices have degree 3 and are all in the same orbit. J. Sedlacek showed in 1970~\cite{sedlacek1970lucas} that the number of spanning trees of $W_n$ is given by 
\[
\tau(W_n) = \left(\frac{3+\sqrt{5}}{2}\right)^{n-1}+\left(\frac{3-\sqrt{5}}{2}\right)^{n-1}-2 
\]
for $n \geq 3$, which is equal to $L_{2n-2} - 2$, where $L_n$ is the $n$-th Lucas number. We find that the number of invariant spanning trees of $W_n$ is not as exciting of a formula. We find that $\ttau(W_n) = 1$ for all $n \ge 5$. In Figure~\ref{fig:wheel-ist} we highlight the invariant spanning tree in $W_6$.

\begin{figure}[h]
    \centering
    \begin{tikzpicture}[scale=2]
        \Vertex[x=0, y=1.18, size=.2, color=black]{1}
        \Vertex[x=-0.55, y=0.5, size=.2, color=black]{2}
        \Vertex[x=-0.75, y=1.5, size=.2, color=black]{3}
        \Vertex[x=0, y=2, size=.2, color=black]{4}
        \Vertex[x=0.75, y=1.5, size=.2, color=black]{5}
        \Vertex[x=0.55, y=0.5, size=.2, color=black]{6}
        \Edge[color=red](2)(1)
        \Edge[color=red](1)(3)
        \Edge[color=red](1)(4)
        \Edge[color=red](1)(5)
        \Edge[color=red](1)(6)
        \Edge[color=black](2)(3)
        \Edge[color=black](2)(6)
        \Edge[color=black](3)(4)
        \Edge[color=black](4)(5)
        \Edge[color=black](5)(6)
    \end{tikzpicture}
    \caption{The wheel graph $W_6$ and its invariant spanning tree highlighted with red edges.}
    \label{fig:wheel-ist}
\end{figure}
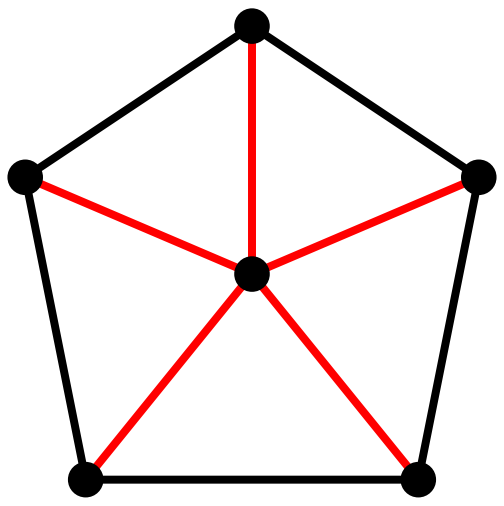
    
\end{example}

All connected graphs with 4 and 5 nodes are given as examples in Appendix A along with their Graph6 code, their automorphism group, the number of spanning trees and number of invariant spanning trees. From this table, we see that for connected graphs with 4 nodes, the list of automorphism groups realized is $\Z_2$, $\Z_2 \oplus \Z_2$, $D_4$, $S_3$ and $S_4$. For connected graphs with 5 nodes, the list of automorphism groups realized expands to $\Z_2$, $\Z_2 \oplus \Z_2$, $S_3 \times \Z_2$, $D_4$, $D_5$, $S_3$, $S_4$ and $S_5$. We note that no connected graph with 4 or 5 nodes has a trivial automorphism group.

\subsection{Computational Results}\label{sec:alg}

Using the construction detailed in Section~\ref{sec:construction-G-gamma}, along with Tutte's theorem, we implemented an algorithm in Python that counts the number of invariant spanning trees of a graph. We note that we did not generate all simple, connected graphs used to run the algorithm. We used the graph6 files made available by Prof. McKay on his website~\cite{McKay}. 

We consider connected graphs with number of vertices that range from $4$ to $10$ acted on by their automorphism groups. The case when $n=2$ is trivial as the only simple, connected graph is $P_2$ and as mentioned in Example~\ref{ex:tree} above, $\tau(P_2) = \ttau(P_2) = 1$. When $n=3$ there are 2 simple, connected graphs: $P_3$ and $C_3$. From Example~\ref{ex:tree} we again get that $\tau(P_3) = \ttau(P_3) = 1$. From Example~\ref{ex:cycle} we get that $\tau(C_3) = 3$ and $\ttau(C_3) = 0$.

To better understand the counts of invariant spanning trees in different contexts, we first divide the graphs into those that have a trivial automorphism group and those that have a non-trivial automorphism group. This is because graphs that have a trivial automorphism group will have $\tau(G)=\ttau(G)$. Out of the graphs with a non-trivial automorphism group, we also count how many have a fixed point set and how many have no fixed point set, but have at least one invertible edge. These details are shown in Table~\ref{tab:graph_counts}.

\begin{table}[h]
    \centering
    \begin{tabular}{|c|p{30mm}|p{30mm}|p{30mm}|p{30mm}|}
    \hline 
       $|V(G)|$ & Simple, connected \newline graphs & graphs with \newline non-trivial $\Aut(G)$ &  non-trivial $\Aut(G)$, \newline $\fix(G) \neq \emptyset$ & non-trivial $\Aut(G)$, \newline $\fix(G) = \emptyset$, invertible edge \\ \hline
        4 & 6 & 6 & 2 & 2 \\ \hline
        5 & 21 & 21 & 16 & 1 \\ \hline
        6 & 112 & 104 & 67 & 22 \\ \hline
        7 & 853 & 709 & 675 & 18 \\ \hline
        8 & 11,117 & 7,565 & 6,938 & 500 \\ \hline
        9 & 261,080 & 129,628 & 129,023 & 384 \\ \hline
        10 & 11,716,571 & 3,876,175 & 3,848,338 & 25,718 \\ \hline
    \end{tabular}
    \caption{Count of relevant graphs.}
    \label{tab:graph_counts}
\end{table}


We note that for $|V(G)| \le 8$, there are more simple, connected graphs with a non-trivial automorphism group and at least one fixed vertex, whereas for $|V(G)| \in \{9, 10\}$ there are more graphs with a trivial automorphism group. For $5 \le |V(G)| \le 10$ we see that the set of graphs with a non-trivial automorphism group and no fixed vertices with at least one invertible edge is the smallest set. We conjecture that these trends continue for graphs with more than 10 vertices.

One of the central differences between the classical setting and the symmetric is that in the symmetric setting existence of invariant spanning trees is not guaranteed. Theorems~\ref{thm: fixed} and~\ref{thm: inverted edge} can be used to determine when a graph admits an invariant spanning tree by simply checking if $\ttau(G)\geq 1$. In Table~\ref{tab:graph_counts_at_least_1} we explicitly calculate the number of graphs which admit invariant spanning trees ($\ttau(G)\geq 1)$. We additionally consider specifically graphs where Aut$(G)$ is nontrivial, dividing into two subcases: with fixed nodes and without fixed nodes but with invertible edges.

\begin{table}[h]
    \centering
    \begin{tabular}{|c|c|c|c|}
    \hline
        $|V(G)|$ & Graphs with $\ttau(G) \ge 1$ & $\Aut(G) \neq \{id\}$ and $\fix(G) \neq \emptyset$ & $\Aut(G) \neq \{id\}$ and $\fix(G) = \emptyset$, invertible edge \\ \hline
        4 & 3 & 2 & 1 \\ \hline
        5 & 12 & 12 & 0 \\  \hline
        6 & 58 & 42 & 8 \\ \hline
        7 & 583 & 439 & 0 \\ \hline
        8 & 8,692 & 4,967 & 173 \\ \hline 
        9 & 236,574 & 105,122 & 0 \\ \hline
        10 & 11,315,706 & 3,463,453  & 11,857  \\ \hline
    \end{tabular}
    \caption{Number of graphs with at least one invariant spanning tree.}
    \label{tab:graph_counts_at_least_1}
\end{table}

In Table~\ref{tab:summary} we compare the maximum number of  spanning trees of all graphs with a given number of nodes to the maximum number of invariant spanning trees in three different settings. We first do this for all connected graphs and highlight these values in the second and third columns of Table~\ref{tab:summary}. Since we consider all graphs, the maximum number of spanning trees is always given by the number of spanning trees of $K_n$ which equals $n^{n-2}$. Recall that when a graph has a trivial automorphism group, then $\tau(G) = \ttau(G)$. Since we consider all connected graphs, the values of $\max \ttau(G)$ are most likely given by graphs with a trivial automorphism group. To verify this, we restrict our search to graphs with a non-trivial automorphism group and recalculate the maximums for $\tau(G)$ and $\ttau(G)$. We highlight these values in columns 4 and 5 of Table~\ref{tab:summary}. Since the automorphism group of $K_n$ is the symmetric group, then the values for $\max \tau(G)$ are the same as in column 2, but we now see a difference in the values for $\max\ttau(G)$ when $|V(G)| \ge 6$. If we restrict our search to graphs with a non-trivial automorphism group and at least one invariant spanning tree, we obtain the values in columns 6 and 7. We now see that the maximum number of invariant spanning trees is the same as when we restrict to just graphs with a non-trivial automorphism group, but the values for $\max\tau(G)$ are different. 

\begin{table}[h]
    \centering
    \begin{tabular}{|c|c|c|c|c|c|c|} 
    \hline
    & \multicolumn{2}{c|}{All graphs}&  \multicolumn{2}{c|}{Non-trivial $\Aut(G)$}
        &  \multicolumn{2}{c|}{Non-trivial $\Aut(G)$ and $\ttau(G) \ge 1$}\\ \hline
         $|V(G)|$  & $\max \tau(G)$ & $\max \ttau(G)$ & $\max \tau(G)$ & $\max \ttau(G)$ &$\max \tau(G)$ & $\max \ttau(G)$ \\ \hline
         4  & 16 & 1 & 16&1&3 & 1 \\ \hline
         5  & 125 & 3 &125 & 3 & 45 & 3 \\ \hline
         6  & 1,296 & 61 & 1,296 & 16 & 360 & 16 \\ \hline
         7  & 16,807 & 1,687 & 16,807 & 120 & 6,125 & 120  \\ \hline
         8  & 262,144 & 38,711 & 262,144 & 1,440 & 80,640 & 1,440 \\ \hline
         9  & 4,782,969 & 705,376 & 4,782,969  & 23,520 & 1,750,329 & 23,520 \\ \hline
         10 & 100,000,000 & 14,690,609 & 100,000,000 & 391,680 & 39,050,000 & 391,680 \\ \hline
    \end{tabular} 
    \caption{Maximum values for $\tau(G)$ and $\ttau(G)$ for graphs with $4 \le |V(G)| \le 10$.}
    \label{tab:summary}
\end{table}

The final count we perform, visible in Table \ref{tab:max-fixed-inv}, compares the maximums for $\tau(G)$ and $\ttau(G)$ depending on the structure of the fixed set. To do this, we restrict the set of graphs we consider to those in the final two columns of Table \ref{tab:summary}, where we have a non-trivial automorphism group and at least one invariant spanning tree. From here, we divide into the two possible cases where we either have a fixed vertex or we do not. This division allows us to see that all maximums appearing in the final two columns of Table \ref{tab:summary} are obtained by graphs with fixed vertices, whereas the maximum number of both $\tau(G)$ and $\ttau(G)$ is always smaller when considering graphs with invariant spanning trees using invertible edges (for $|V(G)|>4$). Note that in Table \ref{tab:max-fixed-inv} there are no entries for the final two columns when $G$ has an odd number of vertices as a graph with an odd number of vertices and an invariant spanning tree must have a fixed vertex due to Theorem \ref{thm: centers}.

\begin{table}[h]
    \centering
    \begin{tabular}{|c|c|c|c|c|} \hline
        & \multicolumn{4}{c|}{Non-trivial $\Aut(G)$, $\ttau(G) \ge 1$} \\ \hline
         & \multicolumn{2}{c|}{ $\fix(G) \neq \emptyset$} & \multicolumn{2}{c|}{$\fix(G) = \emptyset$, invertible edge} \\ \hline
         $|V(G)|$  & $\max \tau(G)$ & $\max \ttau(G)$ & $\max \tau(G)$ & $\max \ttau(G)$ \\ \hline
        4 & 3 & 1 & 1 & 1 \\ \hline
        5 & 45 & 3 & - & - \\ \hline
        6 & 360 & 16 & 225 & 10 \\ \hline
        7 & 6,125 & 120 & - & - \\ \hline
        8 & 80,640 & 1,440 & 38,416 & 153 \\ \hline
        9 & 1,750,329 & 23,520 & - & - \\ \hline
        10 & 39,050,000 & 391,680 & 15,249,025 & 3,124\\ \hline
    \end{tabular}
    \caption{This table looks at graphs with a non-trivial automorphism group and finds the maximum value for $\tau(G)$ and $\ttau(G)$.}
    \label{tab:max-fixed-inv}
\end{table}

For graphs with a non-trivial automorphism group and at least one invariant spanning tree (last column of Table~\ref{tab:summary}), we find the graphs that achieve these maximums. When $|V(G)| = 4$, there are 3 graphs that attain the maximum value. These graphs are the path graph, the star graph and the paw graph. The star graph has $\Aut(G) = S_3$ and for both the path graph and the paw graph, $\Aut(G) = \Z_2$. When $|V(G)| = 5$ there is one graph (Graph6 code DU$\{$) that attains the maximum value and has $\Aut(G) = \Z_2$. When $6 \le |V(G)| \le 9$, there are exactly two graphs for each number of vertices that attain the maximum, and they all have $\Aut(G) = \Z_2$. Finally when $|V(G)|=10$, there are 4 graphs that attain the maximum and all of these graphs have $\Aut(G) = \Z_2$. The graphs with 4 and 5 nodes can be found in Appendix A. Figure~\ref{fig:graph-maxs} shows the graphs that attain the maximum values for $6 \le |V(G)| \le 10$.

Since each graph that attains this maximum has a $\Z_2$ action, we wondered if the graph has a fixed point set, and if so, how large it is. For each of these graphs, excluding the case when the graph is a tree ($P_4$ and $K_{1,3}$), the fixed point set had size $|V(G)| - 2$ and the $\Z_2$ action swapped two vertices in the graph. We show these graphs in Figure~\ref{fig:graph-maxs} highlighting the fixed vertices in black and non-fixed vertices in white. These observations lead to the following conjecture:

\begin{conjecture}
    For $|V(G)| \geq 5$, the maximum number of invariant spanning trees obtained by a graph with non-trivial automorphism group is obtained only by graphs which have automorphism group $\Z_2$ and $|\fix(G)|=|V(G)|-2$
\end{conjecture}

\begin{figure}[h]
\begin{subfigure}{0.45\textwidth}
    \centering
    \begin{tikzpicture}
    \def\rx{2.0} 
    \def\ry{2.0} 

    \foreach \i in {0,...,5} {
      \pgfmathsetmacro{\angle}{180 - \i*60}
      \pgfmathsetmacro{\vx}{\rx*cos(\angle)}
      \pgfmathsetmacro{\vy}{\ry*sin(\angle)}
      \ifnum\i=1
        \Vertex[x=\vx, y=\vy, size=0.3, color=white]{\i}
      \else\ifnum\i=2
        \Vertex[x=\vx, y=\vy, size=0.3, color=white]{\i}
      \else
        \Vertex[x=\vx, y=\vy, size=0.3, color=black]{\i}
      \fi\fi
    }

    \Edge(0)(3)
    \Edge(0)(4)
    \Edge(0)(5)
    \Edge(1)(4)
    \Edge(1)(5)
    \Edge(2)(4)
    \Edge(2)(5)
    \Edge(3)(5)
    \Edge(4)(5)
  \end{tikzpicture}
    \caption{Graph ECzw with $|V(G)|=6$.}
    \label{fig:max6}
    \end{subfigure}
    \begin{subfigure}{0.45\textwidth}
    \centering
    \begin{tikzpicture}
    \def\rx{2.0} 
    \def\ry{2.0} 

    \foreach \i in {0,...,5} {
      \pgfmathsetmacro{\angle}{180 - \i*60}
      \pgfmathsetmacro{\vx}{\rx*cos(\angle)}
      \pgfmathsetmacro{\vy}{\ry*sin(\angle)}
      \ifnum\i=1
        \Vertex[x=\vx, y=\vy, size=0.3, color=white]{\i}
      \else\ifnum\i=2
        \Vertex[x=\vx, y=\vy, size=0.3, color=white]{\i}
      \else
        \Vertex[x=\vx, y=\vy, size=0.3, color=black]{\i}
      \fi\fi
    }

    \Edge(0)(3)
    \Edge(0)(4)
    \Edge(0)(5)
    \Edge(1)(2)
    \Edge(1)(4)
    \Edge(1)(5)
    \Edge(2)(4)
    \Edge(2)(5)
    \Edge(3)(5)
    \Edge(4)(5)
  \end{tikzpicture}
    \caption{Graph EQzw with $|V(G)|=6$.}
    \label{fig:max6b}
    \end{subfigure}
    \hfill 
    \\
    
    \begin{subfigure}{0.45\textwidth}
    \centering
    \begin{tikzpicture}
    \def\rx{2.0} 
    \def\ry{2.0} 

    \foreach \i in {0,...,6} {
      \pgfmathsetmacro{\angle}{90 + (1.5 - \i)*360/7}
      \pgfmathsetmacro{\vx}{\rx*cos(\angle)}
      \pgfmathsetmacro{\vy}{\ry*sin(\angle)}
      \ifnum\i=1
        \Vertex[x=\vx, y=\vy, size=0.3, color=white]{\i}
      \else\ifnum\i=2
        \Vertex[x=\vx, y=\vy, size=0.3, color=white]{\i}
      \else
        \Vertex[x=\vx, y=\vy, size=0.3, color=black]{\i}
      \fi\fi
    }

    \Edge(0)(3)
    \Edge(0)(4)
    \Edge(0)(5)
    \Edge(0)(6)
    \Edge(1)(4)
    \Edge(1)(5)
    \Edge(1)(6)
    \Edge(2)(4)
    \Edge(2)(5)
    \Edge(2)(6)
    \Edge(3)(5)
    \Edge(3)(6)
    \Edge(4)(6)
    \Edge(5)(6)
  \end{tikzpicture}
    \caption{Graph FCzvw  with $|V(G)|=7$.}
    \label{fig:max7}
\end{subfigure}
    \begin{subfigure}{0.45\textwidth}
    \centering
        \begin{tikzpicture}
    \def\rx{2.0} 
    \def\ry{2.0} 

    \foreach \i in {0,...,6} {
      \pgfmathsetmacro{\angle}{90 + (1.5 - \i)*360/7}
      \pgfmathsetmacro{\vx}{\rx*cos(\angle)}
      \pgfmathsetmacro{\vy}{\ry*sin(\angle)}
      \ifnum\i=1
        \Vertex[x=\vx, y=\vy, size=0.3, color=white]{\i}
      \else\ifnum\i=2
        \Vertex[x=\vx, y=\vy, size=0.3, color=white]{\i}
      \else
        \Vertex[x=\vx, y=\vy, size=0.3, color=black]{\i}
      \fi\fi
    }

    \Edge(0)(3)
    \Edge(0)(4)
    \Edge(0)(5)
    \Edge(0)(6)
    \Edge(1)(2)
    \Edge(1)(4)
    \Edge(1)(5)
    \Edge(1)(6)
    \Edge(2)(4)
    \Edge(2)(5)
    \Edge(2)(6)
    \Edge(3)(5)
    \Edge(3)(6)
    \Edge(4)(6)
    \Edge(5)(6)
  \end{tikzpicture}
    \caption{Graph FQzvw with $|V(G)|=7$.}
\end{subfigure}
\hfill 
    \\

     \begin{subfigure}{0.45\textwidth}
    \centering
    \begin{tikzpicture}
    \def\rx{2.0} 
    \def\ry{2.0} 

    \foreach \i in {0,...,7} {
      \pgfmathsetmacro{\angle}{157.5 - \i*45}
      \pgfmathsetmacro{\vx}{\rx*cos(\angle)}
      \pgfmathsetmacro{\vy}{\ry*sin(\angle)}
      \ifnum\i=1
        \Vertex[x=\vx, y=\vy, size=0.3, color=white]{\i}
      \else\ifnum\i=2
        \Vertex[x=\vx, y=\vy, size=0.3, color=white]{\i}
      \else
        \Vertex[x=\vx, y=\vy, size=0.3, color=black]{\i}
      \fi\fi
    }

    \Edge(0)(3)
    \Edge(0)(4)
    \Edge(0)(5)
    \Edge(0)(7)
    \Edge(1)(4)
    \Edge(1)(5)
    \Edge(1)(6)
    \Edge(1)(7)
    \Edge(2)(4)
    \Edge(2)(5)
    \Edge(2)(6)
    \Edge(2)(7)
    \Edge(3)(5)
    \Edge(3)(6)
    \Edge(3)(7)
    \Edge(4)(6)
    \Edge(4)(7)
    \Edge(5)(6)
    \Edge(5)(7)
    \Edge(6)(7)
  \end{tikzpicture}
    \caption{Graph GCzr$\sim\{$ with $|V(G)|=8$.}
    \label{fig:max8}
\end{subfigure}
    \begin{subfigure}{0.45\textwidth}
    \centering
    \begin{tikzpicture}
    \def\rx{2.0} 
    \def\ry{2.0} 

    \foreach \i in {0,...,7} {
      \pgfmathsetmacro{\angle}{157.5 - \i*45}
      \pgfmathsetmacro{\vx}{\rx*cos(\angle)}
      \pgfmathsetmacro{\vy}{\ry*sin(\angle)}
      \ifnum\i=1
        \Vertex[x=\vx, y=\vy, size=0.3, color=white]{\i}
      \else\ifnum\i=2
        \Vertex[x=\vx, y=\vy, size=0.3, color=white]{\i}
      \else
        \Vertex[x=\vx, y=\vy, size=0.3, color=black]{\i}
      \fi\fi
    }

    \Edge(0)(3)
    \Edge(0)(4)
    \Edge(0)(5)
    \Edge(0)(7)
    \Edge(1)(2)
    \Edge(1)(4)
    \Edge(1)(5)
    \Edge(1)(6)
    \Edge(1)(7)
    \Edge(2)(4)
    \Edge(2)(5)
    \Edge(2)(6)
    \Edge(2)(7)
    \Edge(3)(5)
    \Edge(3)(6)
    \Edge(3)(7)
    \Edge(4)(6)
    \Edge(4)(7)
    \Edge(5)(6)
    \Edge(5)(7)
    \Edge(6)(7)
  \end{tikzpicture}
    \caption{Graph GQy$\sim$v$\{$ with $|V(G)|=8$.}
\end{subfigure}
\hfill 
    \\
    
    \begin{subfigure}{0.45\textwidth}
    \centering
    \begin{tikzpicture}
    \def\rx{2.0} 
    \def\ry{2.0} 

    \foreach \i in {0,...,8} {
      \pgfmathsetmacro{\angle}{150 - \i*40}
      \pgfmathsetmacro{\vx}{\rx*cos(\angle)}
      \pgfmathsetmacro{\vy}{\ry*sin(\angle)}
      \ifnum\i=1
        \Vertex[x=\vx, y=\vy, size=0.3, color=white]{\i}
      \else\ifnum\i=2
        \Vertex[x=\vx, y=\vy, size=0.3, color=white]{\i}
      \else
        \Vertex[x=\vx, y=\vy, size=0.3, color=black]{\i}
      \fi\fi
    }

    \Edge(0)(3)
    \Edge(0)(4)
    \Edge(0)(5)
    \Edge(0)(6)
    \Edge(0)(7)
    \Edge(0)(8)
    \Edge(1)(5)
    \Edge(1)(6)
    \Edge(1)(7)
    \Edge(1)(8)
    \Edge(2)(5)
    \Edge(2)(6)
    \Edge(2)(7)
    \Edge(2)(8)
    \Edge(3)(4)
    \Edge(3)(5)
    \Edge(3)(7)
    \Edge(3)(8)
    \Edge(4)(6)
    \Edge(4)(7)
    \Edge(4)(8)
    \Edge(5)(6)
    \Edge(5)(7)
    \Edge(5)(8)
    \Edge(6)(8)
    \Edge(7)(8)
  \end{tikzpicture}

    \caption{Graph HCfv $\hat{}$ z$\sim$ with $|V(G)|=9$.}
    \label{fig:max9}
\end{subfigure}
    \begin{subfigure}{0.45\textwidth}
    \centering
    \begin{tikzpicture}
    \def\rx{2.0} 
    \def\ry{2.0} 

    \foreach \i in {0,...,8} {
      \pgfmathsetmacro{\angle}{150 - \i*40}
      \pgfmathsetmacro{\vx}{\rx*cos(\angle)}
      \pgfmathsetmacro{\vy}{\ry*sin(\angle)}
      \ifnum\i=1
        \Vertex[x=\vx, y=\vy, size=0.3, color=white]{\i}
      \else\ifnum\i=2
        \Vertex[x=\vx, y=\vy, size=0.3, color=white]{\i}
      \else
        \Vertex[x=\vx, y=\vy, size=0.3, color=black]{\i}
      \fi\fi
    }

    \Edge(0)(3)
    \Edge(0)(4)
    \Edge(0)(5)
    \Edge(0)(6)
    \Edge(0)(7)
    \Edge(0)(8)
    \Edge(1)(2)
    \Edge(1)(5)
    \Edge(1)(6)
    \Edge(1)(7)
    \Edge(1)(8)
    \Edge(3)(4)
    \Edge(3)(5)
    \Edge(3)(7)
    \Edge(3)(8)
    \Edge(2)(5)
    \Edge(2)(6)
    \Edge(2)(7)
    \Edge(2)(8)
    \Edge(4)(6)
    \Edge(4)(7)
    \Edge(4)(8)
    \Edge(5)(6)
    \Edge(5)(7)
    \Edge(5)(8)
    \Edge(6)(8)
    \Edge(7)(8)
  \end{tikzpicture}
    \caption{Graph HQju$\sim$z$\sim$ with $|V(G)|=9$.}
    \end{subfigure}
    \hfill 
    \\
    \end{figure}
    \begin{figure}\ContinuedFloat

    \begin{subfigure}{0.45\textwidth}
    \centering
    \begin{tikzpicture}
    \def\rx{2.0} 
    \def\ry{2.0} 

    \foreach \i in {0,...,9} {
      \pgfmathsetmacro{\angle}{144 - \i*36}
      \pgfmathsetmacro{\vx}{\rx*cos(\angle)}
      \pgfmathsetmacro{\vy}{\ry*sin(\angle)}
      \ifnum\i=1
        \Vertex[x=\vx, y=\vy, size=0.3, color=white]{\i}
      \else\ifnum\i=2
        \Vertex[x=\vx, y=\vy, size=0.3, color=white]{\i}
      \else
        \Vertex[x=\vx, y=\vy, size=0.3, color=black]{\i}
      \fi\fi
    }

    \Edge(0)(3)
    \Edge(0)(4)
    \Edge(0)(5)
    \Edge(0)(6)
    \Edge(0)(7)
    \Edge(0)(8)
    \Edge(0)(9)
    \Edge(1)(5)
    \Edge(1)(6)
    \Edge(1)(7)
    \Edge(1)(8)
    \Edge(1)(9)
    \Edge(2)(5)
    \Edge(2)(6)
    \Edge(2)(7)
    \Edge(2)(8)
    \Edge(2)(9)
    \Edge(3)(4)
    \Edge(3)(5)
    \Edge(3)(7)
    \Edge(3)(9)
    \Edge(4)(6)
    \Edge(4)(7)
    \Edge(4)(8)
    \Edge(4)(9)
    \Edge(5)(6)
    \Edge(5)(7)
    \Edge(5)(8)
    \Edge(5)(9)
    \Edge(6)(8)
    \Edge(6)(9)
    \Edge(7)(8)
    \Edge(7)(9)
    \Edge(8)(9)
  \end{tikzpicture}
    \caption{Graph ICfv $\hat{}$ zn$\sim$w with $|V(G)|=10$.}
    \label{fig:max9}
\end{subfigure}
    \begin{subfigure}{0.45\textwidth}
    \centering
    \begin{tikzpicture}
    \def\rx{2.0} 
    \def\ry{2.0} 

    \foreach \i in {0,...,9} {
      \pgfmathsetmacro{\angle}{144 - \i*36}
      \pgfmathsetmacro{\vx}{\rx*cos(\angle)}
      \pgfmathsetmacro{\vy}{\ry*sin(\angle)}
      \ifnum\i=1
        \Vertex[x=\vx, y=\vy, size=0.3, color=white]{\i}
      \else\ifnum\i=2
        \Vertex[x=\vx, y=\vy, size=0.3, color=white]{\i}
      \else
        \Vertex[x=\vx, y=\vy, size=0.3, color=black]{\i}
      \fi\fi
    }

    \Edge(0)(3)
    \Edge(0)(4)
    \Edge(0)(5)
    \Edge(0)(6)
    \Edge(0)(7)
    \Edge(0)(8)
    \Edge(0)(9)
    \Edge(1)(5)
    \Edge(1)(6)
    \Edge(1)(7)
    \Edge(1)(8)
    \Edge(1)(9)
    \Edge(2)(5)
    \Edge(2)(6)
    \Edge(2)(7)
    \Edge(2)(8)
    \Edge(2)(9)
    \Edge(3)(4)
    \Edge(3)(5)
    \Edge(3)(7)
    \Edge(3)(8)
    \Edge(3)(9)
    \Edge(4)(6)
    \Edge(4)(7)
    \Edge(4)(8)
    \Edge(4)(9)
    \Edge(5)(6)
    \Edge(5)(7)
    \Edge(5)(8)
    \Edge(5)(9)
    \Edge(6)(8)
    \Edge(6)(9)
    \Edge(7)(9)
    \Edge(8)(9)
  \end{tikzpicture}
    \caption{Graph ICfv $\hat{}$ z$\}$$\sim$w with $|V(G)|=10$.}
    \end{subfigure}
    \hfill 
    \\

    \begin{subfigure}{0.45\textwidth}
    \centering
    \begin{tikzpicture}
    \def\rx{2.0} 
    \def\ry{2.0} 

    \foreach \i in {0,...,9} {
      \pgfmathsetmacro{\angle}{144 - \i*36}
      \pgfmathsetmacro{\vx}{\rx*cos(\angle)}
      \pgfmathsetmacro{\vy}{\ry*sin(\angle)}
      \ifnum\i=1
        \Vertex[x=\vx, y=\vy, size=0.3, color=white]{\i}
      \else\ifnum\i=2
        \Vertex[x=\vx, y=\vy, size=0.3, color=white]{\i}
      \else
        \Vertex[x=\vx, y=\vy, size=0.3, color=black]{\i}
      \fi\fi
    }

    \Edge(0)(3)
    \Edge(0)(4)
    \Edge(0)(5)
    \Edge(0)(6)
    \Edge(0)(7)
    \Edge(0)(8)
    \Edge(0)(9)
    \Edge(1)(2)
    \Edge(1)(5)
    \Edge(1)(6)
    \Edge(1)(7)
    \Edge(1)(8)
    \Edge(1)(9)
    \Edge(3)(4)
    \Edge(3)(5)
    \Edge(3)(7)
    \Edge(3)(9)
    \Edge(2)(5)
    \Edge(2)(6)
    \Edge(2)(7)
    \Edge(2)(8)
    \Edge(2)(9)
    \Edge(4)(6)
    \Edge(4)(7)
    \Edge(4)(8)
    \Edge(4)(9)
    \Edge(5)(6)
    \Edge(5)(7)
    \Edge(5)(8)
    \Edge(5)(9)
    \Edge(6)(8)
    \Edge(6)(9)
    \Edge(7)(8)
    \Edge(7)(9)
    \Edge(8)(9)
  \end{tikzpicture}
    \caption{Graph IQju$\sim$z $\hat{}$ $\sim$w with $|V(G)|=10$.}
    \end{subfigure}
    \begin{subfigure}{0.45\textwidth}
    \centering
    \begin{tikzpicture}
    \def\rx{2.0} 
    \def\ry{2.0} 

    \foreach \i in {0,...,9} {
      \pgfmathsetmacro{\angle}{144 - \i*36}
      \pgfmathsetmacro{\vx}{\rx*cos(\angle)}
      \pgfmathsetmacro{\vy}{\ry*sin(\angle)}
      \ifnum\i=1
        \Vertex[x=\vx, y=\vy, size=0.3, color=white]{\i}
      \else\ifnum\i=2
        \Vertex[x=\vx, y=\vy, size=0.3, color=white]{\i}
      \else
        \Vertex[x=\vx, y=\vy, size=0.3, color=black]{\i}
      \fi\fi
    }

    \Edge(0)(3)
    \Edge(0)(4)
    \Edge(0)(5)
    \Edge(0)(6)
    \Edge(0)(7)
    \Edge(0)(8)
    \Edge(0)(9)
    \Edge(1)(2)
    \Edge(1)(5)
    \Edge(1)(6)
    \Edge(1)(7)
    \Edge(1)(8)
    \Edge(1)(9)
    \Edge(3)(4)
    \Edge(3)(5)
    \Edge(3)(7)
    \Edge(3)(8)
    \Edge(3)(9)
    \Edge(2)(5)
    \Edge(2)(6)
    \Edge(2)(7)
    \Edge(2)(8)
    \Edge(2)(9)
    \Edge(4)(6)
    \Edge(4)(7)
    \Edge(4)(8)
    \Edge(4)(9)
    \Edge(5)(6)
    \Edge(5)(7)
    \Edge(5)(8)
    \Edge(5)(9)
    \Edge(6)(8)
    \Edge(6)(9)
    \Edge(7)(9)
    \Edge(8)(9)
  \end{tikzpicture}
    \caption{Graph IQju$\sim$z$\}$$\sim$w with $|V(G)|=10$.}
    \end{subfigure}
    \hfill 
    \\
\caption{Graphs that attain the max value for $\ttau(G)$ with non-trivial automorphism group and at least one invariant spanning tree. Black vertices are part of the fixed point set and white vertices are swapped with a $\Z_2$ action.}
\label{fig:graph-maxs}
\end{figure}




\newpage
\printbibliography

@article{jordan1869assemblages,
  title={Sur les assemblages de lignes.},
  author={Jordan, Camille},
  year={1869},
  publisher={Walter de Gruyter, Berlin/New York, Berlin, New York}
}

@article{kano1990spanning,
  title={Spanning trees fixed by automorphisms of a graph},
  author={Kano, Mikio and Sakamoto, Akio},
  journal={Discrete mathematics},
  volume={82},
  number={2},
  pages={219--222},
  year={1990},
  publisher={Elsevier}
}

@article{sedlacek1970lucas,
  title={Lucas number in graph theory},
  author={Sedl{\'a}cek, Jir{\i}},
  journal={Mathematics (Geometry and Graph theory)(Chech), Univ. Karlova, Prague},
  pages={111--115},
  year={1970}
}

@article{zahn1971graph,
  title={Graph-theoretical methods for detecting and describing gestalt clusters},
  author={Zahn, Charles T},
  journal={IEEE Transactions on computers},
  volume={100},
  number={1},
  pages={68--86},
  year={1971},
  publisher={IEEE}
}

@article{bandelt1999median,
  title={Median-joining networks for inferring intraspecific phylogenies.},
  author={Bandelt, Hans-Jurgen and Forster, Peter and R{\"o}hl, Arne},
  journal={Molecular biology and evolution},
  volume={16},
  number={1},
  pages={37--48},
  year={1999}
}

@inproceedings{christofides2022worst,
  title={Worst-case analysis of a new heuristic for the travelling salesman problem},
  author={Christofides, Nicos},
  booktitle={Operations Research Forum},
  volume={3},
  number={1},
  pages={20},
  year={2022},
  organization={Springer}
}

@article{shepelevtseva2019invariant,
  title={Invariant spanning trees for quadratic rational maps},
  author={Shepelevtseva, Anastasia and Timorin, Vladlen},
  journal={Arnold Mathematical Journal},
  volume={5},
  number={4},
  pages={435--481},
  year={2019},
  publisher={Springer}
}

@article{kirchhoff1847ueber,
  title={Ueber die Aufl{\"o}sung der Gleichungen, auf welche man bei der Untersuchung der linearen Vertheilung galvanischer Str{\"o}me gef{\"u}hrt wird},
  author={Kirchhoff, Gustav},
  journal={Annalen der Physik},
  volume={148},
  number={12},
  pages={497--508},
  year={1847},
  publisher={WILEY-VCH Verlag, Leipzig}
}

@misc{McKay, 
title={Graphs}, url={https://users.cecs.anu.edu.au/~bdm/data/graphs.html}, journal={Combinatorial Data}, author={McKay, Brendan}}

@book{tutte2001graph,
  title={Graph theory},
  author={Tutte, William Thomas},
  volume={21},
  year={2001},
  publisher={Cambridge university press}
}

\newpage

\section{Appendix A}

\begin{longtable}{l|c||c|l}

\hline \hline

\cline{1-4}
 &\multirow{12}{*}{\vspace{4em}\begin{minipage}[t]{.3\linewidth}\centering
 
 \includegraphics[width=.4\linewidth]{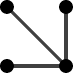}
 
 \end{minipage}}&\multirow{12}{*}{\vspace{4em}\begin{minipage}{.3\linewidth}\centering\includegraphics[width=.4\linewidth]{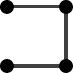}\end{minipage}}&\\*
 $G : \text{CF}$&&&$G : \text{CU}$\\*\cline{1-1}\cline{4-4}
 &&&\\*
 $\Aut(G) : S_3$&&&$\Aut(G) : \Z_2$\\*\cline{1-1}\cline{4-4}
 &&&\\*
 $\tau(G) : 1$&&&$\tau(G) :1$ \\*\cline{1-1}\cline{4-4}
 &&& \\*
 $\ttau(G) : 1 $&&&$\ttau(G) : 1$ \\*\cline{1-1}\cline{4-4}\hline\hline 

 \cline{1-4}
 &\multirow{12}{*}{\vspace{4em}\begin{minipage}[t]{.3\linewidth}\centering\includegraphics[width=.4\linewidth]{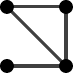}\end{minipage}}&\multirow{12}{*}{\vspace{4em}\begin{minipage}{.3\linewidth}\centering\includegraphics[width=.4\linewidth]{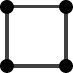}\end{minipage}}&\\*
 $G : \text{CV}$&&&$G : \text{C $]$}$\\*\cline{1-1}\cline{4-4}
 &&&\\*
 $\Aut(G) : \Z_2$&&&$\Aut(G) :D_4$\\*\cline{1-1}\cline{4-4}
 &&&\\*
 $\tau(G) : 3$&&&$\tau(G) :4$ \\*\cline{1-1}\cline{4-4}
 &&& \\*
 $\ttau(G) : 1$&&&$\ttau(G) : 0$ \\*\cline{1-1}\cline{4-4}\hline\hline  

  \cline{1-4}
 &\multirow{12}{*}{\vspace{4em}\begin{minipage}[t]{.3\linewidth}\centering\includegraphics[width=.4\linewidth]{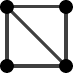}\end{minipage}}&\multirow{12}{*}{\vspace{4em}\begin{minipage}{.3\linewidth}\centering\includegraphics[width=.4\linewidth]{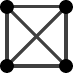}\end{minipage}}&\\*
 $G : \text{C $\hat{}$}$&&&$G : \text{C$\sim$}$\\*\cline{1-1}\cline{4-4}
 &&&\\*
 $\Aut(G) : \Z_2 \oplus \Z_2$&&&$\Aut(G) : S_4$\\*\cline{1-1}\cline{4-4}
 &&&\\*
 $\tau(G) : 8$&&&$\tau(G) :16$ \\*\cline{1-1}\cline{4-4}
 &&& \\*
 $\ttau(G) : 0$&&&$\ttau(G) : 0$ \\*\cline{1-1}\cline{4-4}\hline\hline  

 \cline{1-4}
 &\multirow{12}{*}{\vspace{4em}\begin{minipage}[t]{.3\linewidth}\centering\includegraphics[width=.5\linewidth]{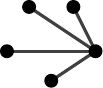}\end{minipage}}&\multirow{12}{*}{\vspace{4em}\begin{minipage}{.3\linewidth}\centering\includegraphics[width=.5\linewidth]{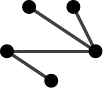}\end{minipage}}&\\*
 $G : \text{D?$\{$}$&&&$G : \text{DCw}$\\*\cline{1-1}\cline{4-4}
 &&&\\*
 $\Aut(G) : S_4 $&&&$\Aut(G) : \Z_2 $\\*\cline{1-1}\cline{4-4}
 &&&\\*
 $\tau(G) : 1$&&&$\tau(G) :1$ \\*\cline{1-1}\cline{4-4}
 &&& \\*
 $\ttau(G) : 1$&&&$\ttau(G) : 1$ \\*\cline{1-1}\cline{4-4}\hline\hline  

 \cline{1-4}
 &\multirow{12}{*}{\vspace{4em}\begin{minipage}[t]{.3\linewidth}\centering\includegraphics[width=.5\linewidth]{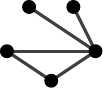}\end{minipage}}&\multirow{12}{*}{\vspace{4em}\begin{minipage}{.3\linewidth}\centering\includegraphics[width=.5\linewidth]{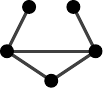}\end{minipage}}&\\*
 $G : \text{DC$\{$}$&&&$G : \text{DEk}$\\*\cline{1-1}\cline{4-4}
 &&&\\*
 $\Aut(G) : \Z_2 \oplus \Z_2 $&&&$\Aut(G) : \Z_2 $\\*\cline{1-1}\cline{4-4}
 &&&\\*
 $\tau(G) : 3$&&&$\tau(G) :3$ \\*\cline{1-1}\cline{4-4}
 &&& \\*
 $\ttau(G) : 1$&&&$\ttau(G) : 1$ \\*\cline{1-1}\cline{4-4}\hline\hline  
\cline{1-4}
 &\multirow{12}{*}{\vspace{4em}\begin{minipage}[t]{.3\linewidth}\centering\includegraphics[width=.5\linewidth]{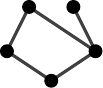}\end{minipage}}&\multirow{12}{*}{\vspace{4em}\begin{minipage}{.3\linewidth}\centering\includegraphics[width=.5\linewidth]{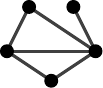}\end{minipage}}&\\*
 $G : \text{DEw}$&&&$G : \text{DE$\{$}$\\*\cline{1-1}\cline{4-4}
 &&&\\*
 $\Aut(G) : \Z_2 $&&&$\Aut(G) : \Z_2 $\\*\cline{1-1}\cline{4-4}
 &&&\\*
 $\tau(G) : 4$&&&$\tau(G) :8$ \\*\cline{1-1}\cline{4-4}
 &&& \\*
 $\ttau(G) : 0$&&&$\ttau(G) : 2$ \\*\cline{1-1}\cline{4-4}\hline\hline
 \end{longtable}

 \newpage

 \begin{longtable}{l|c||c|l}
 \hline \hline
 \cline{1-4}
 &\multirow{12}{*}{\vspace{4em}\begin{minipage}[t]{.3\linewidth}\centering\includegraphics[width=.5\linewidth]{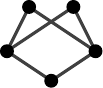}\end{minipage}}&\multirow{12}{*}{\vspace{4em}\begin{minipage}{.3\linewidth}\centering\includegraphics[width=.5\linewidth]{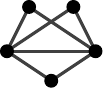}\end{minipage}}&\\*
 $G : \text{DFw}$&&&$G : \text{DF$\{$}$\\*\cline{1-1}\cline{4-4}
 &&&\\*
 $\Aut(G) : S_3 \times \Z_2 $&&&$\Aut(G) : S_3 \times \Z_2$\\*\cline{1-1}\cline{4-4}
 &&&\\*
 $\tau(G) : 12$&&&$\tau(G) :20$ \\*\cline{1-1}\cline{4-4}
 &&& \\*
 $\ttau(G) : 0$&&&$\ttau(G) : 0$ \\*\cline{1-1}\cline{4-4}\hline\hline

 \cline{1-4}
 &\multirow{12}{*}{\vspace{4em}\begin{minipage}[t]{.3\linewidth}\centering\includegraphics[width=.5\linewidth]{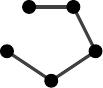}\end{minipage}}&\multirow{12}{*}{\vspace{4em}\begin{minipage}{.3\linewidth}\centering\includegraphics[width=.5\linewidth]{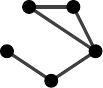}\end{minipage}}&\\*
 $G : \text{DQo}$&&&$G : \text{DQw} $\\*\cline{1-1}\cline{4-4}
 &&&\\*
 $\Aut(G) : \Z_2 $&&&$\Aut(G) : \Z_2$\\*\cline{1-1}\cline{4-4}
 &&&\\*
 $\tau(G) : 1$&&&$\tau(G) :3$ \\*\cline{1-1}\cline{4-4}
 &&& \\*
 $\ttau(G) : 1$&&&$\ttau(G) : 1$ \\*\cline{1-1}\cline{4-4}\hline\hline

 \cline{1-4}
 &\multirow{12}{*}{\vspace{4em}\begin{minipage}[t]{.3\linewidth}\centering\includegraphics[width=.5\linewidth]{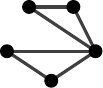}\end{minipage}}&\multirow{12}{*}{\vspace{4em}\begin{minipage}{.3\linewidth}\centering\includegraphics[width=.5\linewidth]{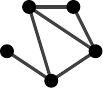}\end{minipage}}&\\*
 $G : \text{DQ$\{$}$&&&$G : \text{DTw} $\\*\cline{1-1}\cline{4-4}
 &&&\\*
 $\Aut(G) : D_4 $&&&$\Aut(G) : \Z_2$\\*\cline{1-1}\cline{4-4}
 &&&\\*
 $\tau(G) : 9$&&&$\tau(G) :8$ \\*\cline{1-1}\cline{4-4}
 &&& \\*
 $\ttau(G) : 1$&&&$\ttau(G) : 0$ \\*\cline{1-1}\cline{4-4}\hline\hline

 \cline{1-4}
 &\multirow{12}{*}{\vspace{4em}\begin{minipage}[t]{.3\linewidth}\centering\includegraphics[width=.5\linewidth]{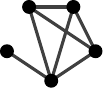}\end{minipage}}&\multirow{12}{*}{\vspace{4em}\begin{minipage}{.3\linewidth}\centering\includegraphics[width=.5\linewidth]{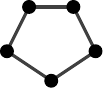}\end{minipage}}&\\*
 $G : \text{DT$\{$}$&&&$G : \text{DUW} $\\*\cline{1-1}\cline{4-4}
 &&&\\*
 $\Aut(G) : S_3 $&&&$\Aut(G) : D_5$\\*\cline{1-1}\cline{4-4}
 &&&\\*
 $\tau(G) : 16$&&&$\tau(G) :5$ \\*\cline{1-1}\cline{4-4}
 &&& \\*
 $\ttau(G) : 1$&&&$\ttau(G) : 0$ \\*\cline{1-1}\cline{4-4}\hline\hline

 \cline{1-4}
 &\multirow{12}{*}{\vspace{4em}\begin{minipage}[t]{.3\linewidth}\centering\includegraphics[width=.5\linewidth]{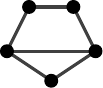}\end{minipage}}&\multirow{12}{*}{\vspace{4em}\begin{minipage}{.3\linewidth}\centering\includegraphics[width=.5\linewidth]{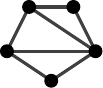}\end{minipage}}&\\*
 $G : \text{DUw}$ &&&$G : \text{DU$\{$ } $\\*\cline{1-1}\cline{4-4}
 &&&\\*
 $\Aut(G) : \Z_2 $&&&$\Aut(G) : \Z_2$\\*\cline{1-1}\cline{4-4}
 &&&\\*
 $\tau(G) : 11$&&&$\tau(G) :21$ \\*\cline{1-1}\cline{4-4}
 &&& \\*
 $\ttau(G) : 1$&&&$\ttau(G) : 3$ \\*\cline{1-1}\cline{4-4}\hline\hline

 \cline{1-4}
 &\multirow{12}{*}{\vspace{4em}\begin{minipage}[t]{.3\linewidth}\centering\includegraphics[width=.5\linewidth]{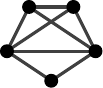}\end{minipage}}&\multirow{12}{*}{\vspace{4em}\begin{minipage}{.3\linewidth}\centering\includegraphics[width=.5\linewidth]{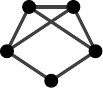}\end{minipage}}&\\*
 $G : \text{DV}\{ $ &&&$G : \text{D $]$ w } $\\*\cline{1-1}\cline{4-4}
 &&&\\*
 $\Aut(G) : \Z_2 \oplus \Z_2 $&&&$\Aut(G) : \Z_2 \oplus \Z_2$\\*\cline{1-1}\cline{4-4}
 &&&\\*
 $\tau(G) : 40$&&&$\tau(G) :24$ \\*\cline{1-1}\cline{4-4}
 &&& \\*
 $\ttau(G) : 0$&&&$\ttau(G) : 0$ \\*\cline{1-1}\cline{4-4}\hline\hline
 \end{longtable}

 \newpage

 \begin{longtable}{l|c||c|l}
     \hline \hline
      \cline{1-4}
 &\multirow{12}{*}{\vspace{4em}\begin{minipage}[t]{.3\linewidth}\centering\includegraphics[width=.5\linewidth]{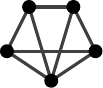}\end{minipage}}&\multirow{12}{*}{\vspace{4em}\begin{minipage}{.3\linewidth}\centering\includegraphics[width=.5\linewidth]{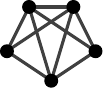}\end{minipage}}&\\*
 $G : \text{D}]\{ $ &&&$G : \text{D } \hat{} \{ $\\*\cline{1-1}\cline{4-4}
 &&&\\*
 $\Aut(G) : D_4 $&&&$\Aut(G) : S_3 \times \Z_2 $\\*\cline{1-1}\cline{4-4}
 &&&\\*
 $\tau(G) : 45$&&&$\tau(G) :75$ \\*\cline{1-1}\cline{4-4}
 &&& \\*
 $\ttau(G) : 1$&&&$\ttau(G) : 0$ \\*\cline{1-1}\cline{4-4}\hline\hline

 \cline{1-4}
 &\multirow{12}{*}{\vspace{4em}\begin{minipage}[t]{.3\linewidth}\centering\includegraphics[width=.5\linewidth]{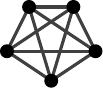}\end{minipage}}&\multirow{12}{*}{\vspace{4em}\begin{minipage}{.3\linewidth}\centering  \end{minipage}}&\\*
 $G : \text{D}\sim\{ $ &&&$  $\\*\cline{1-1}\cline{4-4}
 &&&\\*
 $\Aut(G) : S_5 $&&&\\*\cline{1-1}\cline{4-4}
 &&&\\*
 $\tau(G) : 125$&&& \\*\cline{1-1}\cline{4-4}
 &&& \\*
 $\ttau(G) : 0$&&& \\*\cline{1-1}\cline{4-4}\hline\hline
 \end{longtable}


\end{document}